\documentclass[11pt]{article}
\usepackage[a4paper,margin=1in]{geometry}
\usepackage{amsmath,amssymb,amsthm,mathtools}
\usepackage{enumitem}
\usepackage[T1]{fontenc}
\usepackage{lmodern,microtype}
\usepackage[hidelinks]{hyperref}
\usepackage{mathrsfs}
\usepackage{bm}
\usepackage[nobysame,msc-links]{amsrefs}

\numberwithin{equation}{section}

\newtheorem{theorem}{Theorem}[section]
\newtheorem{proposition}[theorem]{Proposition}
\newtheorem{lemma}[theorem]{Lemma}
\newtheorem{corollary}[theorem]{Corollary}
\theoremstyle{definition}
\newtheorem{definition}[theorem]{Definition}
\theoremstyle{remark}
\newtheorem{remark}[theorem]{Remark}

\newcommand{\R}{\mathbb{R}}
\newcommand{\Hh}{\mathbb{H}}
\newcommand{\cE}{\mathcal{E}}
\newcommand{\cV}{\mathcal{V}}
\newcommand{\cA}{\mathcal{A}}
\newcommand{\gam}{\gamma}
\newcommand{\Om}{\Omega}

\newcommand{\ip}[2]{\left\langle #1,#2\right\rangle}

\newcommand{\HH}{\mathbb H^1}
\newcommand{\Rcal}{\mathcal R}

\newcommand{\Wcal}{\mathcal W}

\hypersetup{pdftitle={Rigidity of Stable CR-Capillary Immersions in the Pansu Ball},pdfauthor={Shitong Niu and Jun Sun}}
\newcommand{\subjclass}[2][2020]{\textit{#1 Mathematics Subject Classification.} #2.}
\newcommand{\keywords}[1]{\textit{Key words and phrases.} #1.}
\hypersetup{pdfkeywords={CR-capillary surfaces, p-mean curvature, first and second variations, stability, rigidity, Heisenberg group, Pansu ball}}
\title{Rigidity of Stable CR-Capillary Immersions in the Pansu Ball}
\author{Shitong Niu \and Jun Sun}
\date{\today}
\begin{document}
\maketitle
\begin{abstract}
We study the volume-constrained capillary problem for the $p$-area of surfaces
in three-dimensional pseudohermitian manifolds. We derive the first variation
and the second variation, extending the
free-boundary framework of Pan--Sun--Zhang. We then prove that compact, connected, oriented $C^{2}$ stable CR-capillary immersions in the standard Pansu ball, with isolated interior singular points, are necessarily embeddings onto coaxial Pansu polar caps or horizontal disks.
\end{abstract}

\begingroup
\renewcommand{\thefootnote}{}
\footnotetext[0]{\subjclass[2020]{53C17, 53A10, 32V20}}
\footnotetext[0]{%
  \keywords{CR-capillary surfaces, $p$-mean curvature,
    stability, Pansu ball}%
}
\endgroup

\section{Introduction}

Geometric variational problems for hypersurfaces form a classical and important topic in Riemannian geometry. Minimal hypersurfaces arise as critical points of the area functional, while constant mean curvature hypersurfaces naturally appear when the enclosed volume is prescribed. When the boundary of a hypersurface is allowed to move on the boundary of a prescribed domain, one is led to the free boundary problem. In the volume-constrained setting, a stationary hypersurface has constant mean curvature and meets the boundary of the ambient domain orthogonally. Gr\"uter and Jost proved the existence of embedded free boundary minimal disks in convex bodies \cite{MR0868522}. Struwe studied the existence of constant mean curvature surfaces with free boundary \cite{MR0926524}, while Ros and Vergasta investigated the stability of free boundary CMC hypersurfaces in convex bodies \cite{MR1338315}. In particular, Nitsche proved that the only stationary surfaces homeomorphic to a disk in a Euclidean ball are totally geodesic disks and spherical caps \cite{MR0784101}.

More generally, replacing the orthogonality condition by a prescribed constant contact angle gives rise to the capillary problem. Let $B$ be a smooth compact domain and let $\Sigma$ be a hypersurface with $\partial\Sigma\subset\partial B$. The classical capillary energy is of the form
\[
 \mathcal E(\Sigma)=A(\Sigma)+\cos\beta\,A(\Omega),
\]
where $\Omega\subset\partial B$ denotes the wetted region andand $\beta\in(0,\pi)$ is the prescribed angle between
the outward unit normals to $\Sigma$ and $\partial B$. Critical points of this energy under volume-preserving variations have constant mean curvature and meet $\partial B$ at the constant angle $\beta$. The capillary problem has been extensively studied from the viewpoints of existence, uniqueness, and stability; see, for instance, Finn \cite{MR0816345}, Wente \cite{MR0607988}, Vogel \cite{MR0889635}, and Ros and Souam \cite{MR1447419}. In particular, Ros and Souam proved that a genus-zero stable capillary surface in a Euclidean ball must be a totally geodesic disk or a spherical cap. The orthogonal case $\beta=\pi/2$ is precisely the free boundary problem. For nonorthogonal contact angles, the boundary term in the second
variation also involves the second fundamental form of the capillary
surface.

In this paper, we are interested in an analogous capillary variational problem in a 3-dimensional pseudohermitian manifold. Let $(N,J,\theta)$ be a 3-dimensional pseudohermitian manifold with boundary $M$. For a surface $\Sigma\subset N$, the natural counterparts of the Riemannian area and mean curvature are the $p$-area and the $p$-mean curvature. Cheng, Hwang, Malchiodi, and Yang developed the theory of $p$-minimal surfaces in pseudohermitian geometry and proved a Bernstein-type theorem in $\Hh^1$ \cite{MR2165405}. Cheng, Chiu, Hwang, and Yang studied umbilicity and the characterization of Pansu spheres in higher-dimensional Heisenberg groups \cite{MR3794892}.

The free boundary analogue of this problem was studied by Pan, Sun, and Zhang \cite{MR4533515}. They introduced free boundary constant $p$-mean curvature surfaces (CPMC) as critical points of the $p$-area under volume-preserving variations whose boundary is free to move on $M$. They also derived a second variation formula, introduced a stability criterion, and constructed stable rotationally symmetric examples intersecting the Pansu sphere. In particular, the free boundary condition is characterized by the tangency of the Legendrian normal of $\Sigma$ to $M$.

Motivated by the classical capillary problem and the free boundary problem in pseudohermitian geometry, we consider surfaces meeting the boundary $M$ at an arbitrary prescribed CR contact angle
\[
 \beta\in(0,\pi).
\]
We use the oriented swept-strip formulation of the CR-capillary energy:
\[
 \mathcal E_\beta(\Sigma_t)
 =\int_{\Sigma_t}e_t^1\wedge\theta
 -\cos\beta\int_{[0,t]\times\partial\Sigma}\psi^*(e_M^1\wedge\theta),
\]
here $\psi:(-\varepsilon,\varepsilon)\times\partial\Sigma\rightarrow M$
is the restriction of the variation to the boundary.

Equation~\eqref{eq:wetting-strip} relates the oriented strip integral
to the change in wetted $p$-area. The case $\beta=\pi/2$ gives the
free boundary problem.

Let $\gamma=\partial\Sigma$ and write $c=\cos\beta$.
The following theorem characterizes the critical points of
$\mathcal E_\beta$ under volume-preserving variations.

\begin{theorem}\label{thm:intro-first}
Let $(N,J,\theta)$ be a 3-dimensional pseudohermitian manifold whose boundary $M$ is a $C^2$ orientable surface. Let $\Sigma\subset N$ be an oriented $C^2$ surface with $\gamma=\partial\Sigma\subset M$, in the variational setting of Section~\ref{sec:prelim}. Assume that $\gamma$ contains only isolated singular points of $\Sigma$ and no singular points of $M$. Then $\Sigma$ is a critical point of the CR-capillary energy under volume-preserving admissible variations if and only if the following conditions are satisfied:
\begin{enumerate}[label=(\roman*)]
 \item $H=\lambda$ for some constant $\lambda$ on the regular part $\Sigma^*$ of $\Sigma$;
\item Along $\gamma\cap\Sigma^*$,
\[
e_1^\Sigma=c\,e_1^M+\sigma e_2^M,
\qquad
\sigma=\pm\sin\beta.
\]
 \item the characteristic curves meet the interior singular curves, if they exist, orthogonally.
\end{enumerate}
\end{theorem}

We also obtain the corresponding characterization when $\gamma=\partial\Sigma$ itself is a singular curve, in terms of the one-sided extensions of the characteristic vector fields. Thus, as in the Riemannian capillary problem, the first variation yields both the constant $p$-mean curvature equation in the interior and the prescribed contact angle condition on the boundary.

Our next purpose is to study the stability of CR-capillary CPMC surfaces. As in the free boundary case, we assume in the second variation calculation that the pseudohermitian torsion vanishes and that the variation is supported away from the singular set.

On $\Sigma^*$, write the initial velocity of the variation as
\[
X=ke_1+fe_2+gT,\qquad h:=f-\alpha g,
\]
where $T$ is the Reeb field and $\alpha$ is determined by
$T+\alpha e_2\in T\Sigma$.

A new feature in comparison with the free boundary case is that the contact angle of the varied surface changes along the variation. If $\varphi_t$ is defined by
\[
 e_1^{\Sigma_t}=\cos\varphi_t\,e_1^M+\sin\varphi_t\,e_2^M,
 \qquad \cos\varphi_0=\cos\beta,\quad\sin\varphi_0=\sigma,
\]
then the variation of $\varphi_t$ contributes to the boundary term in the second variation formula. This is analogous to the Riemannian capillary problem.

Our second main result is the following second variation formula.

\begin{theorem}\label{thm:intro-second}
Let $(N,J,\theta)$ be a torsion-free 3-dimensional pseudohermitian manifold with $C^2$ orientable boundary $M$, and let $\Sigma$ be a CR-capillary CPMC surface with prescribed contact angle $\beta$. Assume that $\Sigma$ contains only isolated singular points and that $\gamma=\partial\Sigma$ contains no singular points of $M$. For every admissible volume-preserving variation supported away from the singular set,
\begin{align*}
 \left.\frac{d^2}{dt^2}\right|_{t=0}\mathcal E_\beta(\Sigma_t)
 ={}&\int_\Sigma
 \left[
 e_1(h)^2
 -4h^2\left(
 e_1(\alpha)+\alpha^2+\frac14H^2+\frac12W
 \right)
 \right]e^1\wedge\theta\\
 &+\int_\gamma h^2\left(
 2\alpha+\frac{H^M-H\cos\beta}{\sigma}
 \right)\theta,
\end{align*}
where $W$ denotes the Webster scalar curvature of $N$.
\end{theorem}

In particular, when $\beta=\pi/2$, the above formula reduces, with our orientation convention, to the second variation formula for free boundary CPMC surfaces obtained by Pan, Sun, and Zhang \cite{MR4533515}.

Finally, we consider CR-capillary CPMC surfaces in the Heisenberg group $\Hh^1$ whose boundary lies on the Pansu sphere $S_1$. The Pansu sphere is a distinguished constant $p$-mean curvature surface in $\Hh^1$ and is conjectured to solve the isoperimetric problem in the Heisenberg group. Pan, Sun, and Zhang constructed stable free boundary Pansu spherical caps in the orthogonal case. We extend this construction to prescribed contact angles in the admissible range determined by the boundary circle and prove that the resulting Pansu spherical caps are stable.

Pan, Sun, and Zhang asked whether the disk and the Pansu spherical caps
are the only stable free-boundary CPMC surfaces in the Pansu ball
\cite{MR4533515}. The following theorem answers this
question under the stated hypotheses and extends the classification
to all $|c|<1$.

\begin{theorem}\label{thm:intro-rigidity}
Let $F:\Sigma\to\overline B_1\subset\HH$ be a $C^2$ immersion of a compact,
connected, oriented surface with nonempty boundary, with
$F(\operatorname{int}\Sigma)\subset B_1$ and $F(\partial\Sigma)\subset S_1$.
Assume that $F(\partial\Sigma)$ contains no singular point of $S_1$
and that the interior singular points of $F$ are isolated. If $F$ is
stationary and stable for the capillary energy with $|c|<1$, then $F$ is an embedding onto
a coaxial Pansu polar cap or a horizontal disk. When $c=0$, the disk is the
central horizontal disk; the other models are precisely the small caps
specified in Corollary~\ref{rig:cor:freeexplicit}.
\end{theorem}

Here stationarity and stability are tested using volume-preserving
admissible immersed variations with compact support in $\Sigma^*$,
as in Section~\ref{rig:sec:statement}. Different sheets of the immersion
may move independently.

The proof follows a characteristic from a boundary height extremum.
If it reaches another regular boundary point, we construct a volume-preserving
variation with negative second variation, contradicting stability. It therefore
reaches an isolated interior singular point on the axis. The local fan at this
point extends to the whole surface.

The remaining sections are organized as follows.
Sections~\ref{sec:prelim}--\ref{sec:second-variation} contain the geometric
preliminaries and the first and second variation formulas.
In Section~\ref{sec:examples}, we construct stable Pansu spherical caps.
In Section~\ref{rig:sec:statement}, we extend the variation
formulas to $C^2$ immersions in the Pansu ball.
In Section~\ref{rig:sec:existence}, we prove that a stable immersion under the hypotheses of Theorem~\ref{rig:thm:main} has an isolated interior singular point.
In Section~\ref{rig:sec:rigidity}, we prove the rigidity theorem and describe the free-boundary models.

\section{Preliminaries and the CR-capillary functional}\label{sec:prelim}

We recall the notation for three-dimensional pseudohermitian manifolds and
their surfaces, using the normalization in \cite{MR4533515}. We then
describe the admissible variations and the CR-capillary functional.

Let $(N,J,\theta)$ be a three-dimensional pseudohermitian manifold with
boundary $M$. The contact form $\theta$ satisfies $\theta\wedge d\theta\ne0$
and determines the horizontal distribution $\xi=\ker\theta$. The CR
structure $J$ acts on $\xi$ and satisfies $J^2=-\mathrm{Id}$. We assume that
the Levi metric
\[
 G(X,Y)=\frac12d\theta(X,JY),\qquad X,Y\in\xi,
\]
is positive definite. The Reeb vector field $T$ is determined by
\[
 \theta(T)=1,\qquad d\theta(T,\cdot)=0.
\]
Extending $J$ by $JT=0$, we equip $N$ with the Riemannian metric and volume
form
\[
 g_\theta(X,Y)=\frac12d\theta(X,JY)+\theta(X)\theta(Y),
 \qquad d\mu_N=\frac12\theta\wedge d\theta.
\]

Choose a local unit horizontal vector field $e_1$ and set $e_2=Je_1$.
The frame $\{e_1,e_2,T\}$ is orthonormal. If $\{e^1,e^2,\theta\}$ is its
dual coframe, then
\[
 d\theta=2e^1\wedge e^2,
 \qquad d\mu_N=e^1\wedge e^2\wedge\theta.
\]
The Tanaka--Webster connection $\nabla$ preserves $J$, $g_\theta$, and $T$.
Its action on the horizontal frame is described by a real one-form $\omega$:
\begin{equation*}
 \nabla e_1=\omega\otimes e_2,
 \qquad
 \nabla e_2=-\omega\otimes e_1.
\end{equation*}
Writing the pseudohermitian torsion in terms of two real functions $a_1$ and
$a_2$, the structure equations take the form
\[
 \begin{aligned}
 de^1&=-e^2\wedge\omega+\theta\wedge(a_1e^1-a_2e^2),\\
 de^2&= e^1\wedge\omega-\theta\wedge(a_2e^1+a_1e^2).
 \end{aligned}
\]
Thus, when the pseudohermitian torsion vanishes,
\[
 de^1=-e^2\wedge\omega,\qquad de^2=e^1\wedge\omega.
\]
Our convention for the Webster scalar curvature is
\[
 W=-\frac12d\omega(e_1,e_2).
\]

The flat model used later is the Heisenberg group $\Hh^1=\R^3$, with group
law
\[
 (x,y,t)\cdot(x',y',t')
 =(x+x',y+y',t+t'+yx'-xy').
\]
Its standard pseudohermitian structure is given by
\[
 \theta=dt+x\,dy-y\,dx,\qquad
 v_1=\partial_x+y\partial_t,\qquad
 v_2=\partial_y-x\partial_t,\qquad Jv_1=v_2.
\]
Here $T=\partial_t$, and $\{v_1,v_2,T\}$ is a left-invariant orthonormal
frame. In this frame $\omega=0$; both the pseudohermitian torsion and $W$
vanish. Moreover,
\[
 d\theta=2\,dx\wedge dy,
 \qquad d\mu_N=dx\wedge dy\wedge dt.
\]

Let $\Sigma$ be an oriented $C^2$ surface in $N$, possibly with boundary.
Its singular set and nonsingular part are denoted by
\[
 S_\Sigma=\{p\in\Sigma:T_p\Sigma=\xi_p\},
 \qquad \Sigma^*=\Sigma\setminus S_\Sigma.
\]
The set $S_\Sigma$ is closed. At each point of $\Sigma^*$, the intersection
$T\Sigma\cap\xi$ is one-dimensional. We choose $e_1$ along this line and
set $e_2=Je_1$. The field $e_1$ is called the characteristic vector field,
and $e_2$ is the Legendrian normal. The integral curves of $e_1$ are
\emph{characteristic curves}; a curve contained in $S_\Sigma$ is called a
\emph{singular curve}.

Since $\nabla_{e_1}e_1$ is horizontal and orthogonal to $e_1$, the
$p$-mean curvature $H$ is defined by
\begin{equation*}
 \nabla_{e_1}e_1=He_2,
 \qquad\text{equivalently } H=\omega(e_1).
\end{equation*}
We call $\Sigma$ $p$-minimal if $H=0$ on $\Sigma^*$, and of constant
$p$-mean curvature if $H$ is constant there.

The part of the tangent plane transverse to $e_1$ is described by the
unique function $\alpha:\Sigma^*\to\R$ satisfying
\begin{equation*}
 V:=T+\alpha e_2\in T\Sigma.
\end{equation*}
Thus $\{e_1,V/\sqrt{1+\alpha^2}\}$ is an orthonormal tangent frame. We choose
the direction of $e_1$ so that this frame agrees with the orientation of
$\Sigma$. The corresponding unit normal is
\begin{equation}\label{eq:normal}
 \nu=\frac{-e_2+\alpha T}{\sqrt{1+\alpha^2}}.
\end{equation}
Let $d\mu_\Sigma$ be the induced Riemannian area form. Restricting the dual
coframe to $\Sigma^*$ gives
\begin{equation}\label{eq:parea-riemannian}
 e^1\wedge\theta=\frac{1}{\sqrt{1+\alpha^2}}\,d\mu_\Sigma,
 \qquad
 e^2\wedge\theta=0,
 \qquad
 e^1\wedge e^2=\alpha e^1\wedge\theta.
\end{equation}
In particular, if $\nu_H=\nu-\theta(\nu)T$ is the horizontal component of
$\nu$, then $e^1\wedge\theta=|\nu_H|d\mu_\Sigma$. This expression extends
continuously by zero on $S_\Sigma$. The $p$-area is therefore
\[
 \cA_p(\Sigma)=\int_\Sigma e^1\wedge\theta
              =\int_\Sigma |\nu_H|\,d\mu_\Sigma.
\]
For an adapted frame extended to a neighborhood of $\Sigma^*$, the
structure equations also give, along $\Sigma^*$,
\[
 d(e^1\wedge\theta)=H\theta\wedge e^1\wedge e^2.
\]

We use the same construction on the nonsingular part of the support
surface $M=\partial N$, writing
\[
 e_1^M,\qquad e_2^M=Je_1^M,\qquad \alpha^M,\qquad H^M,
\]
where
\begin{equation*}
 T+\alpha^M e_2^M\in TM.
\end{equation*}
The frame on $M$ is chosen so that
$(-e_2^M+\alpha^M T)/\sqrt{1+(\alpha^M)^2}$ is its outward unit normal.
The form $e_M^1\wedge\theta$ is then the outward oriented $p$-area form
of $M$.

When it is necessary to distinguish the two adapted frames, we write
$e_i^\Sigma$ and $e_i^M$, $i=1,2$. Otherwise, we abbreviate
$e_i^\Sigma$ to $e_i$.

Surfaces are assumed to be \(C^2\) up to their boundary. The general second variation formula is derived for sufficiently smooth data on the regular set.
Section~\ref{rig:sec:statement} justifies their use for \(C^2\) immersions in \(\mathbb H^1\).

First suppose that $\Sigma$ and a region $M^+\subset M$ bound a domain
$\Omega\subset N$. With the induced boundary orientations, we write
\[
 \partial\Omega=\Sigma\cup M^+,
 \qquad
 \cV(\Omega)=\int_\Omega\frac12\theta\wedge d\theta,
 \qquad
 \cA_p(M^+)=\int_{M^+}e_M^1\wedge\theta.
\]
An admissible variation is a smooth family
\[
 F:(-\varepsilon,\varepsilon)\times\Sigma\longrightarrow N,
 \qquad F_0=\mathrm{id},
\]
for which $\Sigma_t=F_t(\Sigma)$ has boundary
$\gamma_t=\partial\Sigma_t\subset M$. The corresponding velocity field can be written
on the nonsingular part as
\begin{equation}\label{eq:X-decomp}
 X_t=\frac{d}{dt}F_t
     =k e_1+f e_2+gT,
 \qquad X_t|_{\gam_t}\in TM.
\end{equation}
The frames and coefficients in this expression are taken along
$\Sigma_t$. We set
\begin{equation*}
 h:=f-\alpha g.
\end{equation*}
Equations~\eqref{eq:normal} and \eqref{eq:parea-riemannian} imply
\begin{equation*}
 \ip{X}{\nu}\,d\mu_\Sigma=-h\,e^1\wedge\theta.
\end{equation*}
The variation is volume-preserving when
$\cV(\Omega_t)=\cV(\Omega_0)$ for all sufficiently small $t$.

Let $M_t^+$ denote the wetted region, with
$\partial\Omega_t=\Sigma_t\cup M_t^+$, and put $\gamma=\partial\Sigma$.
The motion of the boundary defines the swept strip
\[
 \psi:(-\varepsilon,\varepsilon)\times\gamma\longrightarrow M,
 \qquad \psi(t,p)=F_t(p).
\]
Boundary integrals use the orientation induced by $\Sigma$.
We give $[0,t]\times\gamma$ the product orientation with the variation
parameter first. Since $\partial M_t^+=-\partial\Sigma_t$, the change in
wetted $p$-area is
\begin{equation}\label{eq:wetting-strip}
 \cA_p(M_t^+)-\cA_p(M_0^+)
 =-\int_{[0,t]\times\gam}\psi^*(e_M^1\wedge\theta).
\end{equation}
For a fixed parameter $\beta\in(0,\pi)$, we define the variational
CR-capillary energy by
\begin{equation*}
 \cE_\beta(\Sigma_t)
 =\int_{\Sigma_t}e_t^1\wedge\theta
 -\cos\beta\int_{[0,t]\times\gam}\psi^*(e_M^1\wedge\theta).
\end{equation*}

\section{First variation and CR-capillary CPMC surfaces}

We first derive the first variation formulas for the enclosed volume, the
$p$-area, and the wetting term.

\begin{proposition}\label{prop:first-var}
Let $X_t$ satisfy \eqref{eq:X-decomp}, with moving support on a regular
portion of the surface. Then
\begin{equation}\label{eq:volume-first}
 \frac{d}{dt}\cV(\Om_t)
 =-\int_{\Sigma_t^*}h\,e_t^1\wedge\theta
 =\int_{\Sigma_t}\ip{X_t}{\nu_t}\,d\mu_{\Sigma_t},
\end{equation}
and, provided $H\in L^1_{\mathrm{loc}}(\Sigma)$,
\begin{equation}\label{eq:parea-first}
 \frac{d}{dt}\int_{\Sigma_t}e_t^1\wedge\theta
 =\int_{\gam_t}i_{X_t}(e_t^1\wedge\theta)
 -\int_{\Sigma_t}Hh\,e_t^1\wedge\theta.
\end{equation}
Moreover,
\begin{equation}\label{eq:wetting-first}
 \frac{d}{dt}
 \int_{[0,t]\times\gam}\psi^*(e_M^1\wedge\theta)
 =\int_{\gam_t}i_{X_t}(e_M^1\wedge\theta).
\end{equation}
Consequently,
\begin{equation}\label{eq:energy-first}
 \frac{d}{dt}\cE_\beta(\Sigma_t)
 =\int_{\gam_t}i_{X_t}
   \bigl((e_t^1-\cos\beta\,e_M^1)\wedge\theta\bigr)
 -\int_{\Sigma_t}Hh\,e_t^1\wedge\theta.
\end{equation}
\end{proposition}

If the support of the variation meets an interior singular curve
$\Gamma$, we apply the first variation formula separately on its two
regular sides. The resulting boundary integrals along $\Gamma$ cancel
for every admissible variation if and only if the characteristic curves
meet $\Gamma$ orthogonally, as in Theorem~\ref{thm:first-regular}.

\begin{proof}
The transport formula for the enclosed region gives
\[
 \frac{d}{dt}\int_{\Om_t}\frac12\theta\wedge d\theta
 =\int_{\Sigma_t}i_{X_t}\frac12(\theta\wedge d\theta).
\]

Since $d\theta=2e_t^1\wedge e_t^2$, using
\eqref{eq:parea-riemannian} and \eqref{eq:X-decomp} yields
\eqref{eq:volume-first}.

For the $p$-area, one uses
\[
 d(e_t^1\wedge\theta)=H\,\theta\wedge e_t^1\wedge e_t^2.
\]
Hence,
\begin{align*}
 \frac{d}{dt}\int_{\Sigma_t}e_t^1\wedge\theta
 &=\int_{\Sigma_t}\mathcal L_{X_t}(e_t^1\wedge\theta)\\
 &=\int_{\Sigma_t}d\,i_{X_t}(e_t^1\wedge\theta)
   +\int_{\Sigma_t}i_{X_t}
     (H\theta\wedge e_t^1\wedge e_t^2),
\end{align*}
which gives \eqref{eq:parea-first}.

For the wetting term, use local coordinates $(t,s)$ and
write
\[
 \psi^*(e_M^1\wedge\theta)=a(t,s)\,dt\wedge ds.
\]
Then
\[
 a(t,s)=(e_M^1\wedge\theta)
       \left(X_t,\frac{\partial\psi}{\partial s}\right),
\]
so differentiation of the integral over $[0,t]\times\gam$ gives
\eqref{eq:wetting-first}.  Combining \eqref{eq:parea-first} and
\eqref{eq:wetting-first} proves \eqref{eq:energy-first}.
\end{proof}

The interior singular set of a $C^2$ constant $p$-mean curvature surface
consists of isolated points and $C^1$ curves with nonvanishing tangent vector;
see \cite{MR3044134} for the general pseudohermitian setting
and \cite{MR2165405} for the Heisenberg case. Across a singular
curve, the one-sided limits $e_2^\pm$ of $e_2^\Sigma$ exist and satisfy
\[
 e_2^+=-e_2^-,
 \qquad
 e_1^\pm=-Je_2^\pm.
\]

\begin{theorem}
\label{thm:first-regular}
Let $(N,J,\theta)$ be a three-dimensional pseudohermitian manifold with
$C^2$ orientable boundary $M$.  Let $\Sigma\subset N$ be an oriented $C^2$ surface
with $\gam=\partial\Sigma\subset M$.  Assume that $\gam$ contains only
isolated singular points of $\Sigma$ and no singular points of $M$.  Then
$\Sigma$ is a critical point of $\cE_\beta$ under volume-preserving admissible
variations if and only if:
\begin{enumerate}[label=(\roman*)]
 \item $H=\lambda$ for some constant $\lambda$ on $\Sigma^*$;
 \item along $\gam\cap\Sigma^*$,
 \begin{equation}\label{eq:first-contact-angle}
   e_1^\Sigma=\cos\beta\,e_1^M+\sigma\,e_2^M,
 \end{equation}
 equivalently
 \begin{equation}\label{eq:first-contact-angle-e2}
   e_2^\Sigma=-\sigma\,e_1^M+\cos\beta\,e_2^M,
 \end{equation}
 where $\sigma=\pm\sin\beta$;
 \item every interior characteristic curve meets an interior singular
 curve orthogonally whenever such a singular curve occurs.
\end{enumerate}
\end{theorem}

\begin{proof}
Introduce the Lagrange-multiplier functional
\[
 \mathcal J_\beta(\Sigma_t)
 =\cE_\beta(\Sigma_t)-\lambda\cV(\Om_t).
\]
For variations supported away from the interior singular set,
Proposition~\ref{prop:first-var} gives
\begin{equation}\label{eq:J-first}
 \mathcal J_\beta'(0)
 =\int_\gam i_X
   \bigl((e^1-\cos\beta\,e_M^1)\wedge\theta\bigr)
 -\int_\Sigma(H-\lambda)h\,e^1\wedge\theta.
\end{equation}
Taking variations supported in the interior of $\Sigma^*$ gives
$H=\lambda$.

Let $X$ be a variational vector field with arbitrary boundary values, with \(X|_\gamma\in TM\). Then the boundary term in \eqref{eq:J-first} must vanish
for every such $X$.  Equivalently,
\begin{equation}\label{eq:boundary-twoform-vanish}
 \left.(e^1-\cos\beta\,e_M^1)\wedge\theta\right|_{TM}=0.
\end{equation}
Write
\[
 e_1^\Sigma-\cos\beta\,e_1^M=a e_1^M+b e_2^M.
\]
Since $e_M^2\wedge\theta$ vanishes on $TM$, condition
\eqref{eq:boundary-twoform-vanish} forces $a=0$.  The unit-length condition
then gives $b^2=\sin^2\beta$. Writing $b=\sigma=\pm\sin\beta$ proves
\eqref{eq:first-contact-angle}; applying $J$ yields
\eqref{eq:first-contact-angle-e2}. The sign of $\sigma$ is determined by
the chosen frames and is locally constant, but it may differ on distinct
boundary pieces.

For (iii), we give the local interface calculation underlying
\cite{MR2435652}. Let $\Gamma$ be an interior singular
curve and choose a neighborhood $B\subset\operatorname{int}\Sigma$ such that
$B\setminus\Gamma=B^+\cup B^-$ consists of two regular sides. Orient
$\Gamma\cap B$ as part of $\partial B^+$ and denote its unit tangent by
$\tau_\Gamma$. Let $e_\pm^1$ be the metric-dual one-forms of the one-sided
limits $e_1^\pm$. Along $\Gamma$ we have
$e_-^1=-e_+^1$ and $\theta(\tau_\Gamma)=0$.
Since $H=\lambda$, applying the first-variation formula on the two regular
sides and passing to the one-sided limits gives, for a variation field $X$
supported in $B$,
\begin{equation}\label{eq:interior-interface-flux}
 \begin{aligned}
 \mathcal J_\beta'(0)
 &=\int_{\Gamma\cap B}i_X\bigl((e_+^1-e_-^1)\wedge\theta\bigr)\\
 &=-2\int_{\Gamma\cap B}\theta(X)
       \ip{e_1^+}{\tau_\Gamma}\,ds,
 \end{aligned}
\end{equation}
where $ds$ is Riemannian arclength. Since $\theta(X)$ can be prescribed
freely along $\Gamma\cap B$, stationarity implies
$\ip{e_1^+}{\tau_\Gamma}=0$, which is (iii). Conversely, (iii) makes
this interface term vanish.

Conversely, assume (i)--(iii).  For a volume-preserving variation,
\eqref{eq:volume-first} gives
\[
 \int_\Sigma h\,e^1\wedge\theta=0.
\]
By (iii), the integral along each interior singular curve vanishes.
Around each isolated interior singular point, the integral over a
shrinking coordinate circle tends to zero, since its absolute value
is bounded by $C\sup_\Sigma|X|$ times the length of the circle.
Since $H=\lambda$, only the exterior boundary term in \eqref{eq:J-first} remains,
and this vanishes on $\gam\setminus S_\Sigma$ by
\eqref{eq:first-contact-angle}.  If
$p_1,\dots,p_k\in\gam$ are isolated singular points, remove disjoint
closed half-balls $B_\delta^+(p_i)$ and set
\[
 \Sigma_\delta=\Sigma\setminus\bigcup_{i=1}^kB_\delta^+(p_i).
\]
Write
\[
 C_{i,\delta}=\partial B_\delta^+(p_i)\setminus\gam,
 \qquad I_{i,\delta}=\gam\cap B_\delta^+(p_i).
\]
We orient $C_{i,\delta}$ as part of $\partial\Sigma_\delta$ and
$I_{i,\delta}$ by the orientation of $\gam$. Applying Stokes' theorem on
the truncated surface and using the contact condition on
$\gam\setminus\bigcup_i I_{i,\delta}$ leaves the boundary remainder
\[
 R_\delta
 =\sum_{i=1}^k\int_{C_{i,\delta}}i_X(e^1\wedge\theta)
 -\cos\beta\sum_{i=1}^k\int_{I_{i,\delta}}i_X(e_M^1\wedge\theta).
\]
The first sum is the $p$-area contribution along the artificial arcs
$C_{i,\delta}$, and the second is the wetting contribution along the
omitted boundary arcs $I_{i,\delta}$.
Since $M$ is nonsingular along $\gam$, both integrands are bounded by
$C|X|$ with respect to Riemannian arclength. Thus
\[
 |R_\delta|
 \le C\sup_\Sigma|X|\sum_{i=1}^k
 \bigl(L(C_{i,\delta})+L(I_{i,\delta})\bigr)
 \longrightarrow 0
 \qquad\text{as }\delta\to0.
\]
For a fixed smooth variation, the differentiated horizontal area density
is locally bounded almost everywhere in surface coordinates, as follows
by writing this density as the norm of the horizontal component of the
oriented area vector. The volume density has the same local boundedness
property. Hence the contributions of the excised half-balls tend to zero,
and passing to the limit in the truncated first variation gives
$\mathcal J_\beta'(0)=\lim_{\delta\to0}R_\delta=0$.
Since the variation preserves volume, this proves stationarity.
\end{proof}

\begin{theorem}
\label{thm:first-singular}
Let $(N,J,\theta)$ and $M$ be as above.  Assume that
$\gam=\partial\Sigma$ is a singular curve of $\Sigma$ and contains no singular
point of $M$.  Then $\Sigma$ is a critical point of $\cE_\beta$ under
volume-preserving admissible variations if and only if:
\begin{enumerate}[label=(\roman*)]
 \item $H=\lambda$ for some constant $\lambda$ on $\Sigma^*$;
 \item after choosing the one-sided extension from $\Sigma^*$ consistently
 with the orientation,
 \begin{equation}\label{eq:singular-boundary-angle}
   e_1^M=\cos\beta\,e_1^+ -\sigma\,e_2^+
   \qquad\text{along }\gam,
 \end{equation}
 where $\sigma=\pm\sin\beta$;
 \item every interior characteristic curve meets an interior singular
 curve orthogonally whenever such a singular curve occurs.
\end{enumerate}
\end{theorem}

\begin{proof}
Fix $p\in\gam$ and choose a one-sided neighborhood $B^+\subset\Sigma$ such
that $B^+\setminus\gam\subset\Sigma^*$.  The fields $e_1^\Sigma,e_2^\Sigma$ extend
continuously from $B^+\setminus\gam$ to $\gam\cap B^+$; denote the limits
by $e_1^+,e_2^+$.  Applying the first-variation formula to a truncated
regular neighborhood and passing to the limit gives the local boundary
term
\begin{equation}\label{eq:singular-local-boundary}
 \int_{\gam\cap B^+}
 i_X\bigl((\widetilde e_+^1-\cos\beta\,e_M^1)\wedge\theta\bigr),
\end{equation}
where $\widetilde e_+^1$ is the dual one-form of $e_1^+$.
Interior variations again imply $H=\lambda$.

Because $\gam$ is singular for $\Sigma$, its tangent is horizontal.  Since
$M$ is regular along $\gam$, for this local pointwise calculation we
parametrize $\gam$ in the direction of the fixed field $e_1^M$, so that
\[
 \dot\gam=e_1^M.
\]
For $X\in TM$, the integrand in \eqref{eq:singular-local-boundary} evaluated
on $\dot\gam$ is
\[
 -\bigl(\widetilde e_+^1(\dot\gam)-\cos\beta\bigr)\theta(X).
\]
Since $\theta(X)$ can be chosen freely, stationarity implies
\[
 \widetilde e_+^1(\dot\gam)=\cos\beta.
\]
Writing
\[
 \dot\gam=\zeta_1 e_1^+ +\zeta_2 e_2^+,
 \qquad \zeta_1^2+\zeta_2^2=1,
\]
we obtain $\zeta_1=\cos\beta$. Define
\[
 \sigma=-\ip{e_1^M}{e_2^+}=-\zeta_2.
\]
Then
\[
 \sigma^2=\zeta_2^2=1-\cos^2\beta=\sin^2\beta,
\]
and \eqref{eq:singular-boundary-angle} follows. The interior singular-curve
condition follows from the local computation
\eqref{eq:interior-interface-flux}.

Conversely, assume (i)--(iii). After treating the interior terms as in
Theorem~\ref{thm:first-regular}, remove a collar of $\gam$ and denote the
resulting artificial boundary, with its induced orientation, by
$\gam_\delta$. The boundary remainder is
\[
\begin{aligned}
 R_\delta
 ={}&
 \int_{\gam_\delta}i_X(e^1\wedge\theta)
 -\int_\gam i_X(\widetilde e_+^1\wedge\theta)
 \\
 &+
 \int_\gam i_X\bigl((\widetilde e_+^1-\cos\beta\,e_M^1)
 \wedge\theta\bigr)
\end{aligned}
\]
The first term tends to zero by the one-sided trace convergence and the
second vanishes by (ii), so
$\mathcal J_\beta'(0)=\lim_{\delta\to0}R_\delta=0$ and hence
$\cE_\beta'(0)=0$ for every volume-preserving admissible variation.
\end{proof}
\begin{definition}\label{def:cr-capillary-cpmc}
	Fix $\beta\in(0,\pi)$. An oriented $C^2$ surface $\Sigma\subset N$
	with $\partial\Sigma\subset M$ is called a \emph{CR-capillary CPMC surface}
	with contact parameter $\cos\beta$ if
	\[
	\left.\frac{d}{dt}\right|_{t=0}\cE_\beta(\Sigma_t)=0
	\]
	for every volume-preserving admissible variation $\{\Sigma_t\}$ of $\Sigma$.
\end{definition}

\section{Second variation and stability}
\label{sec:second-variation}

We now assume that $(N,J,\theta)$ is torsion free.  Denote its Webster
scalar curvature by $W$.  We also assume that $\Sigma$ contains only isolated
singular points, that $\gam$ contains no singular point of $M$, and that the
variation fields are supported away from $S_\Sigma$.  The interior evolution
identities used below are those of the free-boundary computation in
\cite{MR4533515}.

In the torsion-free case,
\begin{equation*}
 de^1=-e^2\wedge\omega,
 \qquad
 de^2=e^1\wedge\omega,
 \qquad
 W=-\frac12d\omega(e_1,e_2).
\end{equation*}

\begin{lemma}\label{lem:ibp}
For smooth functions $u,v$ with compact support away from $S_\Sigma$,
\begin{equation}\label{eq:ibp}
 \int_\gam uv\,\theta
 -\int_\Sigma u\,e_1(v)\,e^1\wedge\theta
 =\int_\Sigma\bigl(e_1(u)+2\alpha u\bigr)v\,e^1\wedge\theta.
\end{equation}
\end{lemma}

\begin{proof}
Since
\[
 d(uv\,\theta)
 =e_1(uv)e^1\wedge\theta+2uv\,e^1\wedge e^2
\]
and $e^1\wedge e^2=\alpha e^1\wedge\theta$, Stokes' theorem gives
\eqref{eq:ibp}.
\end{proof}

Let $\Sigma$ be a CR-capillary CPMC surface satisfying
\eqref{eq:first-contact-angle}.  Since $X|_\gam\in TM$, decomposition
\eqref{eq:X-decomp} gives the boundary tangency relation
\begin{equation}\label{eq:capillary-tangency}
 \sigma\,k+\cos\beta\,f=\alpha^M g.
\end{equation}
Define
\begin{equation*}
 \rho:=\frac{\alpha^M-\alpha\cos\beta}{\sigma},
 \qquad
 \tau:=\frac{\alpha^M\cos\beta-\alpha}{\sigma}.
\end{equation*}
Then a nonzero tangent vector field to $\gam$ is
\begin{equation}\label{eq:Y-boundary}
 Y=T+\rho e_1^\Sigma+\alpha e_2^\Sigma
   =T+\tau e_1^M+\alpha^M e_2^M.
\end{equation}

\begin{lemma}\label{lem:compatibility}
Along $\gam$,
\begin{equation}\label{eq:compatibility}
 \rho H+e_1^\Sigma(\alpha)+2\alpha^2
 =\tau H^M+e_1^M(\alpha^M)+2(\alpha^M)^2.
\end{equation}
\end{lemma}

\begin{proof}
Along the boundary the two horizontal frames differ by the constant rotation
\eqref{eq:first-contact-angle}.  Therefore their Tanaka--Webster connection
one-forms agree on $T\gam$.  In particular,
\[
 \omega(Y)=\omega^M(Y).
\]
For an adapted surface frame in the torsion-free case one has
\begin{equation*}
 \omega(e_1)=H,
 \qquad
 \omega(T+\alpha e_2)=e_1(\alpha)+2\alpha^2,
\end{equation*}
The same identities hold on \(M\). Using \eqref{eq:Y-boundary}, we obtain \eqref{eq:compatibility}.
\end{proof}

\begin{lemma}\label{lem:angle-evolution}
Along $\gam_t$, define $\varphi_t$ by
\begin{equation}\label{eq:phi-def}
 e_1^{\Sigma_t}=\cos\varphi_t\,e_1^M+\sin\varphi_t\,e_2^M,
 \qquad \cos\varphi_0=\cos\beta,\quad\sin\varphi_0=\sigma.
\end{equation}
Then
\begin{equation}\label{eq:angle-evolution}
 \dot\varphi:=
 \left.\frac{d\varphi_t}{dt}\right|_{t=0}
 =e_1(h)+
 \left(2\alpha-H\frac{\cos\beta}{\sigma}+H^M\frac{1}{\sigma}\right)h.
\end{equation}
\end{lemma}

\begin{proof}
Let $D_t$ denote covariant differentiation along the variation and set
\[
 \omega_t:=\left.
 \left\langle D_t e_1^{\Sigma_t},e_2^{\Sigma_t}\right\rangle
 \right|_{t=0}.
\]
This scalar is the temporal connection coefficient of the moving adapted
frame. Differentiating \eqref{eq:phi-def} with respect to $t$ and using
preservation of the Levi metric and $J$ gives
\begin{equation}\label{eq:phidot-connection}
 \dot\varphi=\omega_t-\omega^M(X).
\end{equation}
The adapted-frame variation identities from \cite{MR4533515}, together with
$h=f-\alpha g$, yield
\begin{equation*}
 \begin{aligned}
 \omega_t
 &=e_1(f)+kH+\alpha\bigl(2f-e_1(g)\bigr)\\
 &=e_1(h)+kH+2\alpha h
 +g\bigl(e_1(\alpha)+2\alpha^2\bigr).
 \end{aligned}
\end{equation*}
From \eqref{eq:capillary-tangency} and $f=h+\alpha g$,
\begin{equation}\label{eq:k-p}
 k=\rho g-\frac{\cos\beta}{\sigma}\,h.
\end{equation}
If $p=\ip{X}{e_1^M}$, the same decomposition in $TM$ gives
\begin{equation}\label{eq:p-boundary}
 p=\tau g-\frac{1}{\sigma}\,h,
 \qquad
 X=p e_1^M+g(T+\alpha^M e_2^M).
\end{equation}
Hence
\begin{equation}\label{eq:omegaM-X}
 \omega^M(X)
 =pH^M+g\bigl(e_1^M(\alpha^M)+2(\alpha^M)^2\bigr).
\end{equation}
Substituting \eqref{eq:k-p}--\eqref{eq:omegaM-X} into
\eqref{eq:phidot-connection} and applying Lemma~\ref{lem:compatibility} yields \eqref{eq:angle-evolution}.
\end{proof}

We now derive the second variation of the capillary functional.  The
$p$-mean curvature evolution in the torsion-free case is
\begin{equation}\label{eq:H-evolution}
 \dot H
 =e_1e_1(h)+2\alpha e_1(h)
 +4h\left(e_1(\alpha)+\alpha^2+\frac14H^2+\frac12W\right)
 +gV(H)+ke_1(H),
\end{equation}
where $V=T+\alpha e_2$; see \cite{MR4533515}.

\begin{theorem}
\label{thm:second-variation}
Let $\Sigma$ be a CR-capillary CPMC surface satisfying the assumptions of this
section, with constant $p$-mean curvature $H$.  Let $\{\Sigma_t\}$ be a
volume-preserving admissible variation.  Then
\begin{align}
\label{eq:second-variation}
 \left.\frac{d^2}{dt^2}\right|_{t=0}\cE_\beta(\Sigma_t)
 ={}&\int_\Sigma
 \left[
 e_1(h)^2
 -4h^2\left(e_1(\alpha)+\alpha^2+\frac14H^2+\frac12W\right)
 \right]e^1\wedge\theta
 \\
 &+\int_\gam
 h^2\left(
 2\alpha+\frac{H^M-H\cos\beta}{\sigma}
 \right)\theta.\notag
\end{align}
\end{theorem}

\begin{proof}
Let $\lambda=H$ and consider the functional
\[
 \mathcal J_\beta(t)=\cE_\beta(\Sigma_t)-\lambda\cV(\Om_t).
\]
At $t=0$, Theorem~\ref{thm:first-regular} gives $H=\lambda$ and
$\cos\varphi_0=\cos\beta,\sin\varphi_0=\sigma$.  The first variation can be written
\begin{equation}\label{eq:Jt-first}
 \mathcal J_\beta'(t)
 =\int_{\gam_t}i_{X_t}
 \bigl((e_t^1-\cos\beta\,e_M^1)\wedge\theta\bigr)
 -\int_{\Sigma_t}(H_t-\lambda)h_t\,e_t^1\wedge\theta.
\end{equation}

For a general angle $\varphi_t$, a direct computation using
$X_t|_{\gam_t}\in TM$ gives, on $T\gam_t$,
\begin{equation*}
 i_{X_t}\bigl((e_t^1-\cos\beta\,e_M^1)\wedge\theta\bigr)
 =h_t\frac{\cos\beta-\cos\varphi_t}{\sin\varphi_t}\,\theta.
\end{equation*}
Then
\begin{equation*}
 \left.\frac{d}{dt}\right|_{t=0}
 \int_{\gam_t}i_{X_t}
 \bigl((e_t^1-\cos\beta\,e_M^1)\wedge\theta\bigr)
 =\int_\gam h\dot\varphi\,\theta.
\end{equation*}
On the other hand, differentiating the interior term in
\eqref{eq:Jt-first} at a CPMC surface gives
\[
 \mathcal J_\beta''(0)
 =\int_\gam h\dot\varphi\,\theta
 -\int_\Sigma h\dot H\,e^1\wedge\theta.
\]
Applying Lemma~\ref{lem:ibp} with $u=h$ and $v=e_1(h)$ gives
\begin{align*}
 -\int_\Sigma h\dot H\,e^1\wedge\theta
 ={}&\int_\Sigma
 \left[
 e_1(h)^2
 -4h^2\left(e_1(\alpha)+\alpha^2+\frac14H^2+\frac12W\right)
 \right]e^1\wedge\theta
 \\
 &-\int_\gam h e_1(h)\,\theta.
\end{align*}
Combining this identity with Lemma~\ref{lem:angle-evolution} yields
\eqref{eq:second-variation}.  Since the variation preserves the enclosed
volume for all $t$, $\cV''(0)=0$ and hence
$\cE_\beta''(0)=\mathcal J_\beta''(0)$.
\end{proof}

By the first variation of the enclosed volume, every volume-preserving
variation satisfies
\begin{equation}\label{eq:mean-zero-h}
 \int_\Sigma h\,e^1\wedge\theta=0.
\end{equation}

\begin{definition}\label{def:stability}
A CR-capillary CPMC surface $\Sigma$ is called \emph{stable} if
\[
 \left.\frac{d^2}{dt^2}\right|_{t=0}\cE_\beta(\Sigma_t)\ge0
\]
for every admissible volume-preserving variation supported away from
$S_\Sigma$.  Equivalently, the quadratic form
\begin{align*}
 Q_\beta(h,h)
 :={}&\int_\Sigma
 \left[
 e_1(h)^2
 -4h^2\left(e_1(\alpha)+\alpha^2+\frac14H^2+\frac12W\right)
 \right]e^1\wedge\theta
 \\
 &+\int_\gam
 h^2\left(2\alpha+\frac{H^M-H\cos\beta}{\sigma}\right)\theta
\end{align*}
should be nonnegative for all admissible $h$ satisfying
\eqref{eq:mean-zero-h}.
\end{definition}

\begin{remark}\label{rem:free-check}
When $\beta=\pi/2$ and $\sigma=1$, the positive-branch convention gives $e_2^\Sigma=-e_1^M$.  Formula
\eqref{eq:second-variation} becomes
\[
 \cE_{\pi/2}''(0)
 =\int_\Sigma
 \left[
 e_1(h)^2
 -4h^2\left(e_1(\alpha)+\alpha^2+\frac14H^2+\frac12W\right)
 \right]e^1\wedge\theta
 +\int_\gam h^2(2\alpha+H^M)\theta.
\]
This is the free-boundary formula of \cite{MR4533515} with the sign choice
$e_2^\Sigma=-e_1^M$.
\end{remark}

\section{Examples: Pansu spherical caps}\label{sec:examples}

We extend the free-boundary cap construction of \cite{MR4533515}*{Proposition 5.5}
to the following range of contact angles. In this section $\sigma=\sin\beta>0$
and $a$ denotes the height of the containing sphere's center. Let $\Hh^1=\R^3$ with coordinates $(x,y,t)$ and standard
pseudohermitian structure
\begin{equation*}
 \theta=dt+x\,dy-y\,dx,
 \qquad T=\partial_t.
\end{equation*}
The contact distribution is spanned by
\begin{equation*}
 v_1=\partial_x+y\partial_t,
 \qquad
 v_2=\partial_y-x\partial_t,
 \qquad Jv_1=v_2.
\end{equation*}
The Pansu sphere $S_1$ is
\begin{equation}\label{eq:S1}
 t=\pm\frac12\left(
 r\sqrt{1-r^2}+\arccos r
 \right),
 \qquad r=\sqrt{x^2+y^2}\le1.
\end{equation}
It has constant $p$-mean curvature $H=2$ and singular set
$\{(0,0,\pm\pi/4)\}$.

For a rotationally symmetric surface
\[
 u(r,t)=F(r^2)-t^2=0,
\]
one may choose
\begin{align*}
 e_1
 &=\frac{(yF'+tx)v_1-(xF'-ty)v_2}
 {r\sqrt{(F')^2+F}},\\
 e_2
 &=\frac{(xF'-ty)v_1+(yF'+tx)v_2}
 {r\sqrt{(F')^2+F}}.
\end{align*}
Its $p$-mean curvature is
\begin{equation}\label{eq:H-rot}
 H
 =-\frac{r^2(2FF''-(F')^2)+F'(F+(F')^2)}
 {r\bigl((F')^2+F\bigr)^{3/2}}.
\end{equation}
For the Pansu sphere, with $s=r^2$,
\begin{equation*}
 F(s)=\frac14\left(\sqrt{s(1-s)}+\arccos\sqrt{s}\right)^2.
\end{equation*}

Under the CR dilation
\[
 (x,y,t)\longmapsto(\delta x,\delta y,\delta^2t),
\]
one obtains the Pansu sphere $S_\lambda$ of $p$-mean curvature $2\lambda$:
\begin{equation*}
 t=\pm\frac{1}{2\lambda^2}
 \left(
 \lambda r\sqrt{1-\lambda^2r^2}+\arccos(\lambda r)
 \right),
 \qquad r\le\lambda^{-1}.
\end{equation*}

\begin{proposition}
\label{prop:Pansu-cap}
Fix $r_0\in(0,1)$ and set
\begin{equation*}
 t_0=\frac12\left(r_0\sqrt{1-r_0^2}+\arccos r_0\right),
 \qquad
 \gam=\{t=t_0\}\cap S_1.
\end{equation*}
Assume that the prescribed contact angle satisfies
\begin{equation}\label{eq:beta-range-cap}
 \arccos r_0<\beta<\frac{\pi}{2}+\arccos r_0.
\end{equation}
Define
\begin{equation}\label{eq:lambda-cap}
 \lambda
 =\cos\beta+\frac{\sqrt{1-r_0^2}}{r_0}\sin\beta
\end{equation}
and
\begin{equation}\label{eq:a-cap}
 a=t_0+\frac{1}{2\lambda^2}
 \left(
 \lambda r_0\sqrt{1-\lambda^2r_0^2}
 +\arccos(\lambda r_0)
 \right).
\end{equation}
Then the lower Pansu spherical cap
\begin{equation*}
 t-a=-\frac{1}{2\lambda^2}
 \left(
 \lambda r\sqrt{1-\lambda^2r^2}
 +\arccos(\lambda r)
 \right),
 \qquad t\le t_0,
\end{equation*}
has constant $p$-mean curvature $H=2\lambda$, meets $S_1$ along $\gam$
with CR contact angle $\beta$ in the orientation convention
\eqref{eq:first-contact-angle} with $\sigma=\sin\beta$, and is stable.
\end{proposition}

\begin{proof}
Put
\[
 \eta_0:=\arcsin r_0\in(0,\pi/2).
\]
Condition \eqref{eq:beta-range-cap} is equivalent to
\[
 \frac{\pi}{2}<\eta_0+\beta<\pi.
\]
Consequently,
\[
 r_0\cos\beta+\sqrt{1-r_0^2}\sin\beta>0,
 \qquad
 r_0\sin\beta-\sqrt{1-r_0^2}\cos\beta>0,
\]
and \eqref{eq:lambda-cap} gives $\lambda>0$ and
$0<\lambda r_0<1$.

Write
\[
 F_1(r)=\tfrac12\bigl(r\sqrt{1-r^2}+\arccos r\bigr),\qquad
 G_\lambda(r)=\lambda^{-2}F_1(\lambda r),\qquad
 t(r)=a-G_\lambda(r),\quad 0\le r\le r_0.
\]
Here $t(r_0)=F_1(r_0)$. Since $t$ is increasing and $F_1$ is decreasing,
$t(r)<F_1(r)$ for $r<r_0$. To show that the cap lies above the lower hemisphere of $S_1$, set $g(r)=t(r)+F_1(r)$. Then
\[
 g'(r)=r^2\left(\frac{\lambda}{\sqrt{1-\lambda^2r^2}}
                 -\frac{1}{\sqrt{1-r^2}}\right),
\]
whose sign is that of $\lambda-1$ for $r>0$. If $\lambda\le1$, then
$g(r)\ge g(r_0)=2F_1(r_0)>0$. If $\lambda\ge1$, then
\[
 g(r)\ge g(0)=F_1(r_0)+G_\lambda(r_0)
                  +\frac\pi4(1-\lambda^{-2})>0.
\]
Thus $-F_1(r)<t(r)<F_1(r)$ in the interior.

Let
\[
 s=(\lambda r)^2,
 \qquad
 G(s)=\frac{1}{4\lambda^4}
 \left(\sqrt{s(1-s)}+\arccos\sqrt{s}\right)^2,
\]
and write the cap as
\[
 u=G(s)-(t-a)^2=0,
 \qquad t<t_0.
\]
The boundary condition $\gam\subset\Sigma$ gives
\begin{equation}\label{eq:a-boundary}
 t_0-a=-\sqrt{G(s_0)},
 \qquad s_0=\lambda^2r_0^2.
\end{equation}

Introduce the horizontal polar frame
\[
 E_r=\cos\phi\,v_1+\sin\phi\,v_2,
 \qquad
 E_\phi=-\sin\phi\,v_1+\cos\phi\,v_2.
\]
Along the cap,
\begin{equation*}
 e_1^\Sigma
 =\frac{(t-a)E_r-\lambda^2G'(s)E_\phi}
 {\sqrt{\lambda^4(G')^2+G}}.
\end{equation*}
The identities
\begin{equation}\label{eq:Gprime-identity}
 \lambda^2G'(s)
 =-\sqrt{G(s)}\left(\frac{s}{1-s}\right)^{1/2},
 \qquad
 \lambda^4(G')^2+G=\frac{G}{1-s}
\end{equation}
therefore give, on the lower hemisphere,
\begin{equation}\label{eq:e1-cap-simple}
 e_1^\Sigma=-\sqrt{1-s}\,E_r+\sqrt{s}\,E_\phi.
\end{equation}
Along $S_1$ we use
\begin{equation}\label{eq:S1-frame-polar}
 e_1^{S_1}=\sqrt{1-r^2}\,E_r+rE_\phi,
 \qquad
 e_2^{S_1}=-rE_r+\sqrt{1-r^2}\,E_\phi.
\end{equation}
At $r=r_0$, equations \eqref{eq:lambda-cap} and
\eqref{eq:beta-range-cap} imply
\begin{align}
 \sqrt{s_0}
 &=r_0\cos\beta+\sqrt{1-r_0^2}\sin\beta,\notag
 \\
 \sqrt{1-s_0}
 &=r_0\sin\beta-\sqrt{1-r_0^2}\cos\beta.
 \label{eq:one-minus-s0-angle}
\end{align}
Substitution into \eqref{eq:e1-cap-simple} and
\eqref{eq:S1-frame-polar} yields
\[
 e_1^\Sigma
 =\cos\beta\,e_1^{S_1}+\sin\beta\,e_2^{S_1}
 \qquad\text{on }\gam.
\]
Thus the cap has the prescribed CR contact angle $\beta$.  Equation
\eqref{eq:a-boundary} gives \eqref{eq:a-cap}, and since the cap is a piece
of $S_\lambda$, its $p$-mean curvature is $H=2\lambda$.

It remains to verify stability.  From $(T+\alpha e_2)(u)=0$ and
\eqref{eq:Gprime-identity},
\begin{equation}\label{eq:alpha-Pansu-cap}
 \alpha=-\frac{\sqrt{1-s}}{r}
 =-\frac{\sqrt{1-\lambda^2r^2}}{r}.
\end{equation}
Since $\alpha$ depends only on $r$, equation \eqref{eq:e1-cap-simple}
gives
\begin{equation*}
 e_1(\alpha)=-\frac1{r^2},
 \qquad
 \alpha^2=\frac1{r^2}-\lambda^2.
\end{equation*}
The standard pseudohermitian structure of $\Hh^1$ has $W=0$, while
$H=2\lambda$.  Hence throughout the cap,
\begin{equation*}
 e_1(\alpha)+\alpha^2+\frac14H^2+\frac12W=0.
\end{equation*}

For the frame \eqref{eq:S1-frame-polar}, a direct computation from
\eqref{eq:H-rot} gives
\begin{equation*}
 H^M=2.
\end{equation*}
At the boundary, \eqref{eq:one-minus-s0-angle} and
\eqref{eq:alpha-Pansu-cap} yield
\begin{equation*}
 \alpha
 =-\sin\beta
 +\frac{\sqrt{1-r_0^2}}{r_0}\cos\beta.
\end{equation*}
Together with \eqref{eq:lambda-cap} and $H=2\lambda$, this gives
\begin{align*}
 2\alpha+\frac{H^M-H\cos\beta}{\sin\beta}
 &=-2\sin\beta
 +2\frac{\sqrt{1-r_0^2}}{r_0}\cos\beta\\
 &\quad
 +\frac{2-2\left(\cos\beta+\frac{\sqrt{1-r_0^2}}{r_0}\sin\beta\right)
 \cos\beta}{\sin\beta}
 =0.
\end{align*}
The interior potential and the boundary coefficient in
Theorem~\ref{thm:second-variation} both vanish. 
\end{proof}

\begin{remark}
When $\beta=\pi/2$, condition \eqref{eq:beta-range-cap} is automatically
satisfied for every $r_0\in(0,1)$, and
\[
 \lambda=\frac{\sqrt{1-r_0^2}}{r_0}.
\]
Thus Proposition~\ref{prop:Pansu-cap} reduces to the stable free-boundary
Pansu spherical cap of \cite{MR4533515}.
\end{remark}

\section{Variations of \texorpdfstring{$C^2$}{C²} capillary immersions in the Pansu ball}\label{rig:sec:statement}
For the rest of the paper, we consider $C^2$ immersions in the unit Pansu ball.
Let $M=S_1$ be the Pansu sphere in \eqref{eq:S1}. With
$r=\sqrt{x^2+y^2}$, write the height function of the upper hemisphere and enclosed ball as
\begin{equation}\label{rig:eq:ball}
 f_1(r)=\frac12\bigl(r\sqrt{1-r^2}+\arccos r\bigr),\qquad
 B_1=\{r<1,\ |t|<f_1(r)\},\qquad S_1=\partial B_1.
\end{equation}
The two singular points of $S_1$ are $P_\pm=(0,0,\pm\pi/4)$.

Let $F:\Sigma\to\overline B_1$ be a $C^2$ immersion of a compact, connected, oriented smooth surface with nonempty boundary, with
\begin{equation}\label{rig:eq:properboundary}
 F(\operatorname{int}\Sigma)\subset B_1,\qquad
 F(\partial \Sigma)\subset S_1\setminus\{P_+,P_-\}.
\end{equation}
All geometric quantities are understood along $F$, and surface integrals
are taken on $\Sigma$ with the induced metric. Write $S_\Sigma$ for the
singular set of the immersion and $\Sigma^*=\Sigma\setminus S_\Sigma$.

An admissible variation $F_\varepsilon$ is a family of $C^2$ immersions, twice continuously differentiable in $\varepsilon$ with values in $C^2(\Sigma,\mathbb R^3)$, satisfying \eqref{rig:eq:properboundary} for small positive and negative $\varepsilon$, with $F_0=F$.

For $\beta\in(0,\pi)$, set $c=\cos\beta$ and
$\mathcal F(s,p)=F_s(p)$. The area, signed swept volume, and wetting terms are
\begin{align}\label{rig:eq:functionals}
 \cA_p(F_\varepsilon)&=\int_\Sigma e_\varepsilon^1\wedge\theta,\\
 \cV(\varepsilon)&=\int_{[0,\varepsilon]\times \Sigma}\mathcal F^*(d\mu_N),\nonumber\\
 \Wcal(\varepsilon)&=-\int_{[0,\varepsilon]\times\partial \Sigma}
                 \mathcal F^*(e_M^1\wedge\theta),\qquad
 \cE_\beta(\varepsilon)=\cA_p(F_\varepsilon)+\cos\beta\,\Wcal(\varepsilon).\nonumber
\end{align}
The $p$-area forms are extended continuously by zero at singular points.
In particular, $\cV(0)=\Wcal(0)=0$. For a separating embedded surface
with the induced boundary orientations, $\cV$ and $\Wcal$ are the
changes in enclosed volume and positive wetted $p$-area, respectively.
For the swept volume of immersed capillary hypersurfaces, see also
\cite{MR3985125}.

Volume preservation means \(\mathcal V(\varepsilon)=0\) for all sufficiently small \(\varepsilon\). In the rigidity argument, stationarity and stability are understood with respect to volume-preserving admissible immersed variations supported in compact subsets of \(\Sigma^*\).

\begin{theorem}\label{rig:thm:main}
Let $F:\Sigma\to\overline B_1$ be a $C^2$ immersion of a compact,
connected, oriented surface with nonempty boundary, satisfying
\eqref{rig:eq:properboundary}, and let $-1<c<1$. Assume:
\begin{enumerate}
\item $F$ is stationary and stable for $\cE_\beta$ under volume-preserving admissible immersed variations;
\item every point of $S_\Sigma\cap\operatorname{int}\Sigma$ is isolated in the interior singular set.
\end{enumerate}
Then $F$ is an embedding. Its image is a polar cap of a Pansu sphere with vertical axis $\{x=y=0\}$ when its constant $p$-mean curvature is nonzero, or a horizontal planar disk when that curvature is zero. In particular, $\Sigma$ is a disk, $S_\Sigma$ consists of exactly one interior point, and
\[
 \partial \Sigma\cap S_\Sigma=\varnothing.
\]                                                                                                       
\end{theorem}

When $c=0$, Corollary~\ref{rig:cor:freeexplicit} describes the models
explicitly and shows that each is a graph over a disk.

We now show that the second variation formula holds for $C^2$ immersions.
The first variation formulas of Proposition~\ref{prop:first-var}
apply locally to the immersion $F$ on its regular part.
If $F$ is stationary, we use a fixed interior variation with nonzero
volume derivative to correct the volume. The argument in the proof
of Theorem~\ref{thm:first-regular} then gives $H=H_0$ on the regular
interior for a single constant $H_0$, and the contact relations
\eqref{eq:first-contact-angle} and \eqref{eq:first-contact-angle-e2}
along the regular boundary.

Using the horizontal polar frame of Section~\ref{sec:examples}, on
$S_1\setminus\{P_\pm\}$ we have
\begin{equation}\label{rig:eq:support-frame}
\begin{aligned}
 e_1^M&=
 \begin{cases}
  \sqrt{1-r^2}\,E_r+rE_\phi,&t>0,\\[2mm]
  E_\phi,&t=0,\\[2mm]
  -\sqrt{1-r^2}\,E_r+rE_\phi,&t<0,
 \end{cases}
 \qquad e_2^M=Je_1^M,\\[2mm]
 \alpha^M&=\operatorname{sgn}(t)\frac{\sqrt{1-r^2}}r,\qquad
 r^2=\frac1{1+(\alpha^M)^2},\qquad H^M=2.
\end{aligned}
\end{equation}
These identities follow by differentiating \eqref{rig:eq:ball} and extend
continuously across the equator, where $r=1$ and $\alpha^M=0$.

For the interior second variation at $C^2$ regularity, see also
\cite{MR2875642}.

\begin{proposition}\label{rig:prop:hessian}
For a regularly supported admissible variation at a stationary immersion,
\begin{equation}\label{rig:eq:Q}
\begin{aligned}
 (\cE_\beta-H\cV)''(0)=Q(h)
 &=\int_\Sigma\bigl((e_1h)^2-(4e_1\alpha+4\alpha^2+H^2)h^2\bigr)
       \,e^1\wedge\theta\\
 &\quad+\int_{\partial \Sigma}
       \left(2\alpha+\frac{2-Hc}{\sigma}\right)h^2\theta.
\end{aligned}
\end{equation}
On each fixed compact regular portion, $Q(h)$ depends continuously
on $h$ in the $C^1$ norm.
\end{proposition}
\begin{proof}
For smooth immersions, the local computation in the proof of
Theorem~\ref{thm:second-variation} gives \eqref{rig:eq:Q} with $W=0$
and $H^M=2$. We differentiate $\cE_\beta-H\cV$ with $H$ fixed at
its initial value, before imposing volume preservation.

It remains to justify the formula at $C^2$ regularity. On the compact
regular moving part, the normal, adapted frames, $\alpha$, and $h$ are
$C^1$, and the coefficients in \eqref{rig:eq:Q} are continuous.

In each interior coordinate chart, choose smooth $F_j$ and $X_j$
such that $F_j\to F$ and $X_j\to X$ in $C^2_{\mathrm{loc}}$.
Equation~\eqref{eq:H-evolution}, with $W=0$, passes to distributions.
Their curvature derivative
terms converge weakly to $gV(H)+ke_1(H)$, which vanishes because $H$
is constant at the limiting immersion. Thus
\[
 \dot H=e_1^2h+2\alpha e_1h+
       (4e_1\alpha+4\alpha^2+H^2)h
\]
holds weakly. The assumed $C^2$-valued differentiability of the variation
makes $\dot H$ continuous. Since $h\in C^1$, the weak product rule gives
\[
 d\bigl(h(e_1h)\theta\bigr)
 =\bigl((e_1h)^2+h\dot H
       -(4e_1\alpha+4\alpha^2+H^2)h^2\bigr)e^1\wedge\theta.
\]
The one-form $h(e_1h)\theta$ is continuous up to the regular boundary,
and the right-hand side is continuous. Applying the weak Stokes formula on a regular neighborhood of the
support of $h$ gives the integration-by-parts identity of
Lemma~\ref{lem:ibp}.

The proof of Lemma~\ref{lem:angle-evolution} differentiates the frames
only once, so it applies directly at $C^2$ regularity. Combining it
with this integration by parts, as in the proof of
Theorem~\ref{thm:second-variation}, gives \eqref{rig:eq:Q}.
Boundedness of its coefficients on a fixed compact regular portion
gives the stated $C^1$ continuity.
\end{proof}

The following two lemmas reduce the proof of instability
to the study of a single characteristic arc.

\begin{lemma}\label{rig:lem:realize}
Let $h\in C^1(\Sigma)$ have compact support in $\Sigma^*$.
At each point of $\operatorname{supp}h\cap\partial\Sigma$,
assume that the characteristic direction $e_1^\Sigma$ is
transverse to $S_1$. If
\[
 \int_\Sigma h\,e^1\wedge\theta=0,
\]
then $h$ is a $C^1$ limit of initial scalar speeds of exactly
volume-preserving admissible immersed variations, supported in a fixed
compact regular neighborhood.
\end{lemma}
\begin{proof}
We adapt the reparametrization in
\cite{MR3528820}, using a scalar correction to
retain the required $C^2$ regularity. Choose a relatively open regular
neighborhood $U$ of the support, with compact closure satisfying the
same boundary restrictions. By transversality, choose a smooth family of ambient vector fields \(Z_p\), tangent to \(S_1\) along \(S_1\), such that
\[
\langle Z_p(F(p)),\nu(p)\rangle>0
\quad\text{on }U.
\]

Let $\Phi(s,p)$ be the time-$s$ flow of $Z_p$ starting at $F(p)$,
with $p$ fixed.

On $(-\delta,\delta)\times U$, write
\[
 \Phi^*(d\mu_N)=E(s,p)\,ds\wedge e^1\wedge\theta,
 \qquad E(0,p)>0,
\]
where $e^1\wedge\theta$ is pulled back from the initial surface.
The density $E$ is $C^1$ in $p$ and smooth in $s$. By
\eqref{eq:volume-first}, the scalar speed of $\Phi$ at $s=0$ is
$-E(0,p)$. Approximate $-h/E(0,\cdot)$ in $C^1$ by smooth functions
$a_j$ with compact support in $U$. Fix a nonzero nonnegative smooth
function $\chi$ compactly supported in $U\cap\operatorname{int}\Sigma$,
and replace $a_j$ by
\[
 a_j-
 \frac{\int_U E(0,p)a_j(p)\,e^1\wedge\theta}
      {\int_U E(0,p)\chi(p)\,e^1\wedge\theta}\,\chi.
\]
The correction tends to zero in $C^1$. Thus, retaining the notation
$a_j$, we have
\[
 \int_U E(0,p)a_j(p)\,e^1\wedge\theta=0,
 \qquad -E(0,\cdot)a_j\longrightarrow h\quad\text{in }C^1.
\]

For each $j$, put
\[
 u_j(t,p)=t a_j(p)+b_j(t)\chi(p),
 \qquad F_{j,t}(p)=\Phi(u_j(t,p),p),
\]
and set $F_{j,t}=F$ outside $U$. Choose $b_j$ by the scalar ODE
\[
 b_j'(t)=
 -\frac{\int_U E(t a_j(p)+b_j(t)\chi(p),p)a_j(p)\,e^1\wedge\theta}
        {\int_U E(t a_j(p)+b_j(t)\chi(p),p)\chi(p)\,e^1\wedge\theta},
 \qquad b_j(0)=0.
\]
The denominator is positive for small $t$ and $b_j$, and the right-hand
side is smooth in these two scalar variables. Hence $b_j$ is smooth,
and the zero-mean identity gives $b_j'(0)=0$. The swept volume satisfies
\[
 \cV_j'(t)=\int_U E(u_j(t,p),p)
       \bigl(a_j(p)+b_j'(t)\chi(p)\bigr)\,e^1\wedge\theta=0.
\]
Since $\cV_j(0)=0$ and $\cV_j'(t)=0$, the families $F_{j,t}$
are volume-preserving admissible variations with initial scalar
speeds $-E(0,\cdot)a_j$.
\end{proof}

\begin{lemma}\label{rig:lem:negativefiber}
Let $F$ be a stationary immersion for $\cE_\beta$ under the volume
constraint, with $|c|<1$. Suppose a full regular characteristic arc joins two regular boundary points and
stays in the interior between them. Parametrize the arc by arclength $s\in[0,L]$. If the fiber form
in \eqref{rig:eq:fiber} is negative for some $\phi\in C^1([0,L])$,
then there exists a regularly supported, volume-preserving admissible
variation with negative second variation.
\end{lemma}
\begin{proof}
Choose a local parameter $\eta$ on $\partial\Sigma$, with $\eta=0$
at the initial point of the given arc. Following $e_1$ from each
boundary point for arclength $s$ gives coordinates $(s,\eta)$
near the arc, in which
\[
 0\le s\le L(\eta),\quad e_1=\partial_s,\quad
 e^1\wedge\theta=m\,ds\wedge d\eta,\quad m>0,\quad m_s=2\alpha m.
\]
The end-time $L$ is $C^1$ by transversality to the support. The oriented fiber form is
\begin{equation}\label{rig:eq:fiber}
\begin{aligned}
 I_\eta(\phi)
 &=\int_0^{L(\eta)}m\bigl(\phi_s^2-(4e_1\alpha+4\alpha^2+H^2)\phi^2\bigr)\,ds\\
 &\quad+\left[m\left(2\alpha+\frac{2-Hc}{\sigma}\right)\phi^2\right]_{s=0}^{s=L(\eta)}.
\end{aligned}
\end{equation}
Rescale the test function to $[0,L(\eta)]$. Its fiber form remains negative
for $\eta$ near zero. Multiplying it by two nonzero smooth cutoffs in $\eta$
with disjoint compact supports in that neighborhood of zero gives functions $h_1,h_2$
with $Q(h_1)<0$ and $Q(h_2)<0$, since $e_1=\partial_s$.
Choose $(a,b)\ne(0,0)$ so that
\[
 \int_\Sigma (a h_1+b h_2)\,e^1\wedge\theta=0.
\]
Disjointness of the supports gives
$Q(a h_1+b h_2)=a^2Q(h_1)+b^2Q(h_2)<0$.
Lemma~\ref{rig:lem:realize} approximates this speed in $C^1$ by speeds of
exactly volume-preserving variations. By the continuity in
Proposition~\ref{rig:prop:hessian}, their second variation is negative
for all sufficiently close approximations.
\end{proof}

\section{Existence of an isolated interior singular point}\label{rig:sec:existence}

We first follow a characteristic from a point where the height attains
a maximum or minimum on a boundary component.
Using the horizontal polar frame of Section~\ref{sec:examples},
\eqref{rig:eq:support-frame} becomes
\begin{equation}\label{rig:eq:support-polar-frame}
 e_1^M=r\alpha^M E_r+rE_\phi,\qquad
 e_2^M=-rE_r+r\alpha^M E_\phi.
\end{equation}

Let $\Rcal=-y\partial_x+x\partial_y$ denote the axial rotation field. Notice
\begin{equation}\label{rig:eq:rotationtheta}
 \theta(\Rcal)=r^2.
\end{equation}

\begin{lemma}\label{rig:lem:selection}
At a maximum or minimum of $t\circ F$ on any boundary component, the corresponding point is nonsingular. Along the regular characteristic followed from that point into $\Sigma$, axial rotation is tangent to the immersed branch. More precisely, its local characteristic variation satisfies
\begin{equation}\label{rig:eq:rotationidentity}
 \partial_\eta(F\circ\widehat\Phi)(s,0)=\Rcal(F(\widehat\Phi(s,0))).
\end{equation}
here $\widehat\Phi(s,\eta)$ is the local characteristic
flow on $\Sigma$.

This characteristic ends in finite time either at another regular boundary point or at an interior singular point whose image lies on $\{x=y=0\}$.
\end{lemma}
\begin{proof}
By \eqref{rig:eq:properboundary}, the boundary avoids the support poles. Thus a nonzero boundary tangent at a height extremum is parallel to $\Rcal$, and can be parametrized as $\gamma'(0)=\Rcal(\gamma(0))$. It has nonzero $\theta$ by \eqref{rig:eq:rotationtheta}, so the corresponding point is nonsingular.

Let $\widehat\Phi(s,\eta)$ denote the local characteristic
flow on $\Sigma$ issued from a boundary parametrization
$\widehat\gamma(\eta)$, with
$F\circ\widehat\gamma=\gamma$ and
$\widehat\Phi(0,\eta)=\widehat\gamma(\eta)$.
\[
 (F\circ\widehat\Phi)(s,\eta)
 =(x(s,\eta),y(s,\eta),t(s,\eta)),\qquad
 (F\circ\widehat\Phi)(0,\eta)=\gamma(\eta).
\]
On a small regular boundary interval, \eqref{eq:first-contact-angle} and
\eqref{rig:eq:support-polar-frame} give the initial horizontal velocity
\[
\begin{aligned}
 x_s(0,\eta)&=(c\alpha^M-\sigma)x(0,\eta)
                   -(c+\sigma\alpha^M)y(0,\eta),\\
 y_s(0,\eta)&=(c+\sigma\alpha^M)x(0,\eta)
                   +(c\alpha^M-\sigma)y(0,\eta),
\end{aligned}
\]
where $\alpha^M$ is evaluated at $\gamma(\eta)$ and $\sigma$ is constant
on this interval. Since $\gamma'(0)=\Rcal(\gamma(0))$ and $\alpha^M$
is invariant under axial rotation, differentiating these initial data
gives, at $(s,\eta)=(0,0)$,
\begin{equation}\label{rig:eq:initialjets}
\begin{aligned}
 x_\eta&=-y,\qquad y_\eta=x,\qquad t_\eta=0,\qquad
 (\alpha^M\circ\gamma)'(0)=0,\\
 x_{s\eta}&=-y_s,\qquad y_{s\eta}=x_s.
\end{aligned}
\end{equation}
Constant-$H$ characteristics satisfy the smooth ambient ODE
\begin{equation}\label{rig:eq:geodesic}
\begin{aligned}
 x_{ss}&=-Hy_s,\qquad y_{ss}=Hx_s,\\
 t_s&=yx_s-xy_s,\qquad x_s^2+y_s^2=1.
\end{aligned}
\end{equation}
Set $a=x_s$ and $b=y_s$. Since the initial data are $C^1$ in $\eta$,
smooth dependence of solutions to \eqref{rig:eq:geodesic} on their
initial data allows us to differentiate in $\eta$. At $\eta=0$ we obtain
\[
 \frac{d}{ds}
 \begin{pmatrix}x_\eta\\y_\eta\\t_\eta\\a_\eta\\b_\eta\end{pmatrix}
 =
 {\begin{pmatrix}
  0&0&0&1&0\\
  0&0&0&0&1\\
  -b&a&0&y&-x\\
  0&0&0&0&-H\\
  0&0&0&H&0
 \end{pmatrix}}
 \begin{pmatrix}x_\eta\\y_\eta\\t_\eta\\a_\eta\\b_\eta\end{pmatrix}.
\]
Since $a_s=-Hb$ and $b_s=Ha$, direct multiplication gives
\[
 \frac{d}{ds}\begin{pmatrix}-y\\x\\0\\-b\\a\end{pmatrix}
 =
 {\begin{pmatrix}
 		0&0&0&1&0\\
 		0&0&0&0&1\\
 		-b&a&0&y&-x\\
 		0&0&0&0&-H\\
 		0&0&0&H&0
 \end{pmatrix}}
\begin{pmatrix}-y\\x\\0\\-b\\a\end{pmatrix}.
\]
The two column vectors satisfy the same linear system and have the same
initial value by \eqref{rig:eq:initialjets}. They therefore agree by
uniqueness. Their first three components give
$(x_\eta,y_\eta,t_\eta)=(-y,x,0)$ along $\eta=0$, which is
\eqref{rig:eq:rotationidentity}. Hence the transverse density along
the selected arc is $m=\theta(\Rcal)=r^2$ by \eqref{rig:eq:rotationtheta}.

If $H=0$, the planar projection of the characteristic is a unit-speed
line. If $H\ne0$, its height is $-s/H$ plus a bounded periodic term.
In either case, a characteristic of infinite length cannot stay in
$\overline B_1$. Thus the selected arc has finite length.

Since $\Sigma$ is compact, the finite-length arc has an endpoint
$q\in\Sigma$. If $q$ is a regular interior point, the characteristic
extends past $q$, contrary to maximality.

At a singular endpoint $q$, continuity of tangent planes and \eqref{rig:eq:rotationidentity} give
$\Rcal(F(q))\in dF_q(T_q\Sigma)=\ker\theta_{F(q)}$. Equation \eqref{rig:eq:rotationtheta} forces $r(F(q))=0$. Such an endpoint cannot belong to $\partial \Sigma$ by \eqref{rig:eq:properboundary}, because that would be a support pole. Hence a singular endpoint is interior and on the axis. If both endpoints are regular, then $r>0$ in the interior of the arc
since $m=r^2>0$, and at its endpoints by \eqref{rig:eq:properboundary}.
\end{proof}

We now use stability to exclude a second regular boundary endpoint.

\begin{proposition}\label{rig:prop:chord}
Suppose the characteristic in Lemma~\ref{rig:lem:selection} has two regular boundary endpoints. Its fiber form takes a negative value, and the immersion is unstable under volume-preserving variations.
\end{proposition}
\begin{proof}
Reverse the orientation of $\Sigma$ and replace
$(\beta,c)$ by $(\pi-\beta,-c)$ if necessary. Both $\cV$ and $\Wcal$ reverse sign, so \eqref{rig:eq:functionals} and stability are unchanged after this replacement. Thus assume $0\le c<1$, so $0<\beta\le\pi/2$, and write $\lambda=H/2$. Parametrize the full chord in the $e_1$ direction from its entry to its exit, translating its $s$ interval if the height extremum was the exit. The signs in \eqref{eq:first-contact-angle} are $\sigma_0=\sin\beta$ and $\sigma_L=-\sin\beta$, because the horizontal component of the outward normal to $S_1$ is a positive multiple of $-e_2^M$.

Set $K=xy_s-yx_s-\lambda r^2$. Since $H=2\lambda$, \eqref{rig:eq:geodesic} gives
\[
 K_s=xy_{ss}-yx_{ss}-2\lambda(xx_s+yy_s)
    =(H-2\lambda)(xx_s+yy_s)=0.
\]
Thus $K$ is constant along each characteristic. We have
\begin{equation}\label{rig:eq:radial}
 t_s=-(K+\lambda r^2),\qquad
 r_s^2=1-(\lambda r+K/r)^2,\qquad
 r_{ss}=K^2/r^3-\lambda^2r.
\end{equation}
The last identity follows directly from the planar equations and holds even
when $r_s=0$. Since $m=r^2$ and $m_s=2\alpha m$,
\begin{equation*}
 \alpha=r_s/r,\qquad 4e_1\alpha+4\alpha^2+H^2=4K^2/r^4.
\end{equation*}
At either endpoint the angle condition gives
\begin{equation}\label{rig:eq:endpoints}
 \alpha=c\alpha^M-\sigma,\qquad
 K/r^2=c-\lambda+\sigma \alpha^M,\qquad
 2\alpha+\frac{2-Hc}{\sigma}=\frac{2cK}{\sigma r^2}.
\end{equation}
The change of parameter $\tau=\int_0^s r(u)^{-2}\,du$ makes the coefficients
of the fiber form constant. With $\ell=\tau(L)$, \eqref{rig:eq:fiber} becomes
\begin{equation*}
 I(h)=
 \int_0^\ell(h_\tau^2-4K^2h^2)\,d\tau
   -\frac{2cK}{\sin\beta}\bigl(h(0)^2+h(\ell)^2\bigr).
\end{equation*}
By Lemma~\ref{rig:lem:negativefiber}, it suffices to find a test
function $h$ on the arc such that $I(h)<0$.

\emph{Case $K=0$.} The endpoint equations give $\alpha_L^M=-\alpha_0^M$ and equal endpoint radii. If $\lambda=0$, $r_s^2=1$ and $r_{ss}=0$, which is impossible for an axis-avoiding chord of positive length with equal endpoint radii. Otherwise $r_{ss}=-\lambda^2r<0$, so there is one radial maximum $\rho=1/|\lambda|$, with $\alpha_0>0$. At entry,
\[
 \alpha_0=\frac{c\lambda-1}{\sin\beta}>0.
\]
Consequently $c>0$, $\lambda>1/c>1$, $\rho<1$, and $\alpha_0^M>0$. The endpoint heights are $\pm f_1(r_b)$. Symmetry of the radial equation and $t_s=-\lambda r^2$ places the maximum at height zero. The upper half of the chord would require
\[
 f_1(r_b)=\int_{r_b}^{\rho}\frac{r^2}{\sqrt{\rho^2-r^2}}\,dr
          =\rho^2 f_1(r_b/\rho)<f_1(r_b),
\]
a contradiction. Thus $K\ne0$.

\emph{Case $cK\ge0$.} The constant test gives
\[
 I(1)=-4K^2\ell-\frac{4cK}{\sin\beta}<0.
\]

\emph{Case $c>0$, $K<0$.} The fiber form is
\begin{equation*}
 I(h)=\int_0^\ell(h_\tau^2-4K^2h^2)\,d\tau
       -\frac{2Kc}{\sin\beta}\bigl(h(0)^2+h(\ell)^2\bigr).
\end{equation*}
Nonnegativity for every test would require
\begin{equation}\label{rig:eq:lengthbound}
 -2K\ell\le\pi-2\beta.
\end{equation}
Indeed, if $\pi-2\beta<-2K\ell<\pi$, taking $h=\cos(2K(\tau-\ell/2))$ gives
\[
 I(h)=-4K\cos^2(K\ell)
                 \left(\frac{c}{\sin\beta}-\tan(-K\ell)\right)<0.
\]
If $-2K\ell>\pi$, taking
$h(\tau)=\sin(\pi\tau/\ell)$ gives $I(h)<0$.
If $-2K\ell=\pi$, then $I(h)=0$, but the associated
bilinear form satisfies $I(h,1)=4K<0$.
Thus $I(h+\varepsilon)<0$ for all sufficiently small
$\varepsilon>0$.

To contradict \eqref{rig:eq:lengthbound} geometrically, use $u=r^{-2}$ to
turn the radial equation into a linear equation in $\tau$.
Equations \eqref{rig:eq:radial} give
\[
 u_\tau=-2\alpha,\quad
 u_{\tau\tau}+4K^2u=2-4K\lambda,\quad
 \alpha^2=(1-2K\lambda)u-\lambda^2-K^2u^2.
\]
Solving the linear equation for $u$, we obtain
\[
u=\frac{1-2K\lambda}{2K^2}+A\cos\psi,
\qquad \psi=-2K\tau+\psi_0,\qquad A\ge0.
\]
Since $u_\tau=-2\alpha$, we have $\alpha=-KA\sin\psi$.
Using the first integral
$\alpha^2=(1-2K\lambda)u-\lambda^2-K^2u^2$, we find
\[
A^2
=\left(u-\frac{1-2K\lambda}{2K^2}\right)^2
+\frac{\alpha^2}{K^2}
=\frac{1-4K\lambda}{4K^4}.
\]
Thus
\begin{equation}\label{rig:eq:phase}
	\begin{aligned}
		u&=\frac{1-2K\lambda+\sqrt{1-4K\lambda}\cos\psi}{2K^2},\\
		\psi_\tau&=-2K,\qquad
		\alpha=-\frac{\sqrt{1-4K\lambda}}{2K}\sin\psi.
	\end{aligned}
\end{equation}
Since the chord exists, $1-4K\lambda\geq 0$.
Using the boundary conditions \eqref{rig:eq:endpoints}
in \eqref{rig:eq:phase}, we obtain
\[
\begin{aligned}
 \sqrt{1-4K\lambda}\cos(\psi_0-\beta)&=2K-c,\\
 \sqrt{1-4K\lambda}\cos(\psi_L+\beta)&=2K-c.
\end{aligned}
\]
In particular $1-4K\lambda>0$. The endpoint phase angle
\[
 \delta=\arccos\left(\frac{2K-c}{\sqrt{1-4K\lambda}}\right)
 \in(\pi/2,\pi]
\]
determines the possible endpoint phases:
$\psi_0-\beta=\pm\delta$ and $\psi_L+\beta=\pm\delta$ modulo $2\pi$.
Their positive differences and \eqref{rig:eq:lengthbound} leave only
\begin{equation*}
 \psi_0=\delta+\beta,\qquad \psi_L=2\pi-\delta-\beta,
 \qquad \delta+\beta<\pi,
\end{equation*}
up to a common multiple of $2\pi$.

It follows that $r$ has one maximum $\rho$, equal endpoint radii $r_b$, and $\alpha_0>0$, $\alpha_L<0$. Equation \eqref{rig:eq:endpoints} gives $\alpha_0^M>0$ and $\alpha_L^M=-\alpha_0^M$, so the heights are again $\pm f_1(r_b)$. If $\lambda\le0$, then $t_s=-(K+\lambda r^2)>0$, contradicting these heights. Therefore $\lambda>0$. At the maximum,
\[
 \lambda\rho+K/\rho=1,\qquad
 -K=\lambda\rho^2-\rho>0,\qquad \lambda>1/\rho.
\]
The alternative value $-1$ would imply $r_{ss}>0$. Since the maximum is inside $B_1$, $\rho<1$. Set
\[
 q(r)=\lambda r+\frac{K}{r}.
\]
Then $q$ is strictly increasing on $[r_b,\rho]$, and
\[
 q(r_b)=r_b(c+\sin\beta\,\alpha_0^M)>0.
\]
Moreover,
\[
 q(r)-\frac{r}{\rho}
 =\left(\lambda-\frac{1}{\rho}\right)\frac{r^2-\rho^2}{r}<0
\]
for $r_b\le r<\rho$. Hence
\[
 0<q(r)<\frac{r}{\rho}<1.
\]
The radius \(r(s)\) is symmetric about \(s=L/2\), and $t_s=-r q(r)$ depends only on $r$, so the radial maximum is at height zero. Therefore
\begin{align*}
	f_1(r_b)&=\int_{r_b}^{\rho}\frac{r q(r)}{\sqrt{1-q(r)^2}}\,dr\\
	&<\int_{r_b}^{\rho}\frac{r^2}{\sqrt{\rho^2-r^2}}\,dr
	=\rho^2 f_1(r_b/\rho)\le f_1(r_b),
\end{align*}
which is a contradiction. Lemma~\ref{rig:lem:negativefiber} finishes the proof.
\end{proof}

Under the hypotheses of Theorem~\ref{rig:thm:main}, choose a height extremum on a boundary component. If the characteristic in Lemma~\ref{rig:lem:selection} had a second regular boundary endpoint, Proposition~\ref{rig:prop:chord} would contradict stability. It therefore ends at an interior singular point on the vertical axis. This point is isolated by the hypothesis on the interior singular set.

\section{The rigidity theorem}\label{rig:sec:rigidity}

We now show that the isolated singular point found in
Section~\ref{rig:sec:existence} determines the entire surface.
By the theorem of Ritor\'e and Rosales
\cite{MR2435652}, a $C^2$ CPMC immersion
near an isolated interior singular point is formed by horizontal
geodesics of the same constant curvature starting from that point
in all horizontal directions.

\begin{lemma}\label{rig:lem:fill}
Suppose a connected compact $C^2$ CPMC immersion satisfying \eqref{rig:eq:properboundary} and \eqref{eq:first-contact-angle} has an isolated interior singular point $p_*$ with $F(p_*)=(0,0,t_*)$. Then $F$ is an embedding onto a coaxial Pansu cap or horizontal disk.
\end{lemma}
\begin{proof}
Let $G(s,\phi)\in\Sigma$ be the point at arc length $s$ on the local
characteristic leaving $p_*$ in direction $\phi\in S^1$. The local theorem
above gives $F(G(s,\phi))=\Gamma(s,\phi)$ for $0<s<\varepsilon$, where
$\Gamma=(x,y,t)$ is the following model. With the characteristics oriented
away from $p_*$, their signed curvature is a common constant
$\kappa\in\{H,-H\}$. For $\kappa\ne0$,
\begin{equation}\label{rig:eq:modelfan}
\begin{aligned}
 x(s,\phi)&=\frac{\sin(\phi+\kappa s)-\sin\phi}{\kappa},\\
 y(s,\phi)&=\frac{\cos\phi-\cos(\phi+\kappa s)}{\kappa},\\
 t(s)&=t_*-\frac{\kappa s-\sin(\kappa s)}{\kappa^2},
 \qquad 0<s<T_*:=\frac{2\pi}{|\kappa|}.
\end{aligned}
\end{equation}
This parametrizes the Pansu sphere of radius $2/|\kappa|$ between its
poles. For $\kappa=0$, set $\Gamma(s,\phi)=(s\cos\phi,s\sin\phi,t_*)$
and $T_*=\infty$. In either case the model is embedded and nonsingular
for $0<s<T_*$.

Fix $s_1\in(0,\varepsilon)$. From each $G(s_1,\phi)$ continue $G$ by the
unit characteristic field on $\Sigma$, with the same orientation as on
the local fan. Then $\partial_s(F\circ G)=dF(\partial_sG)$ is the
outgoing unit characteristic direction along $F$. For each fixed
$\phi$, the lifted curve's image and the model curve therefore satisfy
the same characteristic system \eqref{rig:eq:geodesic}. Writing
$a=x_s$ and $b=y_s$, this system is
\[
 \frac{d}{ds}(x,y,t,a,b)=(a,b,ya-xb,-\kappa b,\kappa a).
\]
The two curves agree near $s_1$, so their positions and horizontal
velocities agree at $s_1$.
Uniqueness for this ODE gives
\[
 F(G(s,\phi))=\Gamma(s,\phi)
\]
throughout the interval on which the lift exists and is regular.

Suppose the maximal common interval ends at $s_0<T_*$ before the model
reaches $S_1$. By unit speed and compactness of $\Sigma$, the lifts
converge uniformly in $\phi$ to points $q_\phi$ as $s\rightarrow s_0$.
Each $q_\phi$ is interior since $F(q_\phi)=\Gamma(s_0,\phi)\in B_1$,
and its immersed tangent plane agrees with the nonsingular model plane
by continuity from the open fan. The local characteristic flow near
this compact set of regular points extends all lifts past $s_0$,
a contradiction.

We show that the fan meets \(S_1\) before \(T_*\). For \(\kappa=0\), this follows from the boundedness of \(B_1\). For \(\kappa\ne0\), suppose otherwise. By compactness and unit speed, the lifted characteristics have continuous limits at \(T_*\). All limits map to the opposite model pole, whose fiber under \(F\) is finite by local injectivity and compactness. Since \(S^1\) is connected, these limits coincide.

Thus the lifted fan extends to a continuous injection \(S^2\to\operatorname{int}\Sigma\). By invariance of domain and compactness, its image is both open and closed, contradicting the connectedness of \(\Sigma\) and \(\partial\Sigma\ne\varnothing\). Hence the fan meets \(S_1\) at some \(L<T_*\), independent of \(\phi\) by rotational symmetry.

Let $D$ be the closed parameter disk $0\le s\le L$, with all angles
identified at $s=0$. Set $G(0)=p_*$ and extend $G$ to $s=L$ by the
unit-speed estimate. Then $F\circ G=\Gamma$ on $D$. Since $\Gamma$
is injective on $D$, so is $G$. Its image $D_\Sigma=G(D)$ is compact,
hence closed in $\Sigma$, and $F$ maps $D_\Sigma$ one-to-one onto
$\Gamma(D)$.

It remains to see that $D_\Sigma$ is open in $\Sigma$. By invariance of
domain, $G(\operatorname{int}D)$ is open in $\operatorname{int}\Sigma$. At
$s=L$ the endpoints lie in $\partial\Sigma$ by \eqref{rig:eq:properboundary}.
Their immersed tangent planes agree with the nonsingular model planes
by continuity. The contact relation \eqref{eq:first-contact-angle}, with
$\sigma\ne0$, makes the characteristics transverse to $S_1$ there.
The endpoint circle is embedded in $\partial\Sigma$, and flowing it a
short distance backwards along the characteristics gives a boundary
collar contained in $D_\Sigma$. Thus $D_\Sigma$ is also open at its
boundary points. Connectedness gives $D_\Sigma=\Sigma$. The compact
immersion $F$ is therefore injective and hence an embedding onto the
model cap or horizontal disk $\Gamma(D)$.
\end{proof}

\begin{proof}[Proof of Theorem~\ref{rig:thm:main}]
Since $F$ is stationary, $H$ is constant on $\Sigma^*$
and \eqref{eq:first-contact-angle} holds along the regular boundary.
In Section~\ref{rig:sec:existence}, we showed that $\Sigma$ has
an isolated interior singular point $p_*$ with $F(p_*)$
on the vertical axis. Lemma~\ref{rig:lem:fill} now gives the claimed embedding. The resulting model has one interior singular pole and a nonsingular latitude boundary.
\end{proof}

In the free boundary case $c=0$, we can write both models as graphs over disks.

\begin{corollary}\label{rig:cor:freeexplicit}
Under the hypotheses of Theorem~\ref{rig:thm:main}, suppose $c=0$.
\item If $H=0$, then
\begin{equation}\label{rig:eq:freedisk}
 F(\Sigma)=\{(x,y,0):x^2+y^2\le1\}.
\end{equation}
Its boundary is the equator of $S_1$, and its unique singular point is the origin.
\item If $H\ne0$, put
\begin{equation*}
 \lambda=\frac{|H|}{2},\qquad
 r_\lambda=\frac1{\sqrt{1+\lambda^2}},
\end{equation*}
and define
\begin{align}\label{rig:eq:freecenter}
 a_\lambda&=f_1(r_\lambda)+\lambda^{-2}f_1(\lambda r_\lambda)
 =\frac1{2\lambda}+\frac12\arctan\lambda
       +\frac1{2\lambda^2}\arctan(\lambda^{-1}),\\
 p_\lambda&=a_\lambda-\frac{\pi}{4\lambda^2}
 =\frac{\lambda+(\lambda^2-1)\arctan\lambda}{2\lambda^2}.\nonumber
\end{align}
For one sign $\epsilon\in\{+1,-1\}$, the entire surface is
\begin{equation}\label{rig:eq:freegraph}
 F(\Sigma)=\left\{(x,y,t):0\le r=\sqrt{x^2+y^2}\le r_\lambda,
 \quad t=\epsilon\bigl(a_\lambda-\lambda^{-2}f_1(\lambda r)\bigr)\right\}.
\end{equation}
Its boundary and unique singular point are respectively
\begin{equation*}
 \partial F(\Sigma)=\{r=r_\lambda,\ t=\epsilon f_1(r_\lambda)\},
 \qquad (0,0,\epsilon p_\lambda).
\end{equation*}
The containing Pansu sphere has radius $\lambda^{-1}=2/|H|$ and vertical center
$(0,0,\epsilon a_\lambda)$, with equation
\begin{equation*}
 |t-\epsilon a_\lambda|=\lambda^{-2}f_1(\lambda r),\qquad 0\le r\le\lambda^{-1}.
\end{equation*}
If $\epsilon=+1$, the surface is the small cap on the lower hemisphere of the sphere centered above the ball; its boundary is on the upper half of $S_1$.
If $\epsilon=-1$, it is the small upper-hemisphere cap of the sphere centered below the ball; its boundary is on the lower half of $S_1$.
More precisely,
\begin{equation}\label{rig:eq:freepositions}
 0<p_\lambda<f_1(r_\lambda)<\frac\pi4<a_\lambda.
\end{equation}
In both cases, the vertical projection $\pi\circ F$, where $\pi(x,y,t)=(x,y)$,
is a global $C^2$ diffeomorphism onto the closed disk centered at the origin
of radius $r_\lambda$ when $H\ne0$ and of radius $1$ when $H=0$.
\end{corollary}
\begin{proof}
By Theorem~\ref{rig:thm:main}, the surface is either a coaxial
Pansu cap or a horizontal disk. We now determine where the
characteristics from the pole first meet $S_1$.

Orient the characteristic direction away from its unique pole and denote it by $\widehat e_1^\Sigma$; its curvature is $\kappa=H$ or $-H$. The corresponding frame and contact sign are changed together if the original direction is reversed. At the boundary this direction exits $B_1$. Since the outward horizontal normal of $S_1$ is $-e_2^M$, the free-boundary condition implies
\[
 \widehat e_1^\Sigma=-e_2^M,\qquad \widehat\sigma=-1.
\]
Using \eqref{rig:eq:support-polar-frame}, the horizontal velocity at a boundary
point satisfies
\begin{equation*}
 x_s=x+\alpha^M y,\qquad y_s=y-\alpha^M x.
\end{equation*}
Consequently
\begin{equation}\label{rig:eq:freeexit}
 r_s=r>0,\qquad
 xy_s-yx_s=-\alpha^M r^2
 \quad\hbox{at the boundary}.
\end{equation}
The conserved quantity
$K=xy_s-yx_s-(\kappa/2)r^2$ vanishes, since the characteristic starts at $x=y=0$. Thus $\alpha^M=-\kappa/2$ at the boundary.

If $H=0$, the polar fan has $r(s)=s$ and constant height. Equation~\eqref{rig:eq:freeexit} gives boundary radius $1$, and $\alpha^M=0$ gives boundary height $0$. The whole horizontal disk is therefore \eqref{rig:eq:freedisk}.

For $H\ne0$, the fan in \eqref{rig:eq:modelfan} has
\[
 r(s)=\frac{\sin(\lambda s)}\lambda,
 \qquad 0<s<\frac\pi\lambda.
\]
Let $L$ be the time when the fan first meets $S_1$. Equation~\eqref{rig:eq:freeexit} yields
\begin{equation*}
 \cos(\lambda L)=\frac{\sin(\lambda L)}\lambda,
 \qquad
 L=\frac{\arctan\lambda}{\lambda}
       <\frac\pi{2\lambda}.
\end{equation*}
The fan therefore stops strictly before the equator of its own sphere. Thus $r$ increases strictly from $0$ to $r_\lambda$.

Since $\alpha^M=-\kappa/2$, the boundary height has sign
$\epsilon=-\operatorname{sgn}\kappa$ and equals
$\epsilon f_1(r_\lambda)$.
The height equation and $K=0$ give
\[
 t_s=-\frac\kappa2r^2=\epsilon\lambda r^2,
 \qquad
 \frac{dt}{dr}=\frac{\epsilon\lambda r^2}
                    {\sqrt{1-\lambda^2r^2}}.
\]
Since
\[
 \frac{d}{dr}\bigl(\lambda^{-2}f_1(\lambda r)\bigr)
 =-\frac{\lambda r^2}{\sqrt{1-\lambda^2r^2}},
\]
integration from the known boundary height proves \eqref{rig:eq:freegraph}, including its chosen hemisphere and sphere center.
The closed forms in \eqref{rig:eq:freecenter} follow from
\[
 \arccos r_\lambda=\arctan\lambda,\qquad
 \arccos(\lambda r_\lambda)=\arctan(\lambda^{-1}).
\]

For the positions, observe that $x+(x^2-1)\arctan x>0$ for every $x>0$.
This is immediate for $x\ge1$. For $0<x<1$, the inequality
$\arctan x<x$ gives
\[
 x+(x^2-1)\arctan x>x-(1-x^2)x=x^3>0.
\]
Applying this with $x=\lambda$ and $x=\lambda^{-1}$ yields
\[
\begin{aligned}
 p_\lambda&=\frac{\lambda+(\lambda^2-1)\arctan\lambda}{2\lambda^2}>0,\\
 a_\lambda-\frac\pi4
 &=\frac{\lambda^{-1}+(\lambda^{-2}-1)\arctan(\lambda^{-1})}{2}>0.
\end{aligned}
\]
Strict decrease of $r\rightarrow\lambda^{-2}f_1(\lambda r)$ gives
$p_\lambda<f_1(r_\lambda)$, and $0<r_\lambda<1$ gives the remaining inequality in \eqref{rig:eq:freepositions}.

Finally the explicit graph is defined on the entire closed disk. The height function has finite derivative at its boundary because $\lambda r_\lambda<1$, and near its pole
\begin{equation*}
 \epsilon\bigl(a_\lambda-\lambda^{-2}f_1(\lambda r)\bigr)
  =\epsilon p_\lambda+\frac{\epsilon\lambda}{3}r^3+O(r^5).
\end{equation*}
It is therefore $C^2$ as a function of $(x,y)$, including the pole. The projection restricted to this graph has a $C^2$ inverse. Combining this with the embedding $F$ proves the stated global $C^2$ diffeomorphism.

The stability of the caps follows from
Proposition~\ref{prop:Pansu-cap} and the isometry
$(x,y,t)\rightarrow(x,-y,-t)$.
For the central disk, the potential and boundary terms
in the second variation vanish.
\end{proof}

\medskip
\noindent\textbf{Acknowledgements.}
The second author is supported by NSFC Nos.~12671074, 12531002.

\medskip
\noindent\textbf{Conflict of Interest.}
The authors have no conflict of interest to declare.

\medskip
\noindent\textbf{Data availability.}
The authors declare that no datasets were generated or analysed during the current study.

\medskip
\noindent\textbf{AI assistance statement.}
During the preparation of this work, the authors used ChatGPT to search and summarize the relevant literature,
polish the language of the manuscript, assist in developing
and reviewing proofs, and assist with calculations based on
explicit computational paths defined by the authors.
After using this tool, the authors reviewed and edited the
content as needed and take full responsibility for the
content of the publication.

\bigskip
\noindent
Shitong Niu, School of Mathematics and Statistics, Wuhan University, Wuhan 430072,
P. R. China.\\
Email: 2020202010024@whu.edu.cn

\medskip
\noindent
Jun Sun, School of Mathematics and Statistics, Wuhan University, Wuhan 430072,
P. R. China.\\
Email: sunjun@whu.edu.cn

\end{document}